\documentclass[11pt]{amsart}

\usepackage{palatino}
\usepackage{amsfonts}
\usepackage{amssymb}
\usepackage{amscd}
\usepackage{xypic}
\usepackage{graphicx}
\usepackage{float}
\usepackage{amsmath}
\usepackage{tikz-cd}

\usepackage{amsmath}
\usepackage{mathrsfs}

\usepackage{epstopdf}

\newtheorem{introtheorem}{Theorem}

\newtheorem{theorem}{Theorem}[section]
\newtheorem{proposition}[theorem]{Proposition}
\newtheorem{corollary}[theorem]{Corollary}

\theoremstyle{definition}
\newtheorem{definition}[theorem]{Definition}

\newtheorem{conjecture/question}[theorem]{Conjecture/Question}

\newtheorem{remark/definition}[theorem]{Remark/Definition}
\newtheorem{terminology/notation}[theorem]{Terminology/Notation}

\def\PP{{\textbf P}}

\def\OO{\mathcal{O}}
\def\cN{\mathcal{N}}
\def\cD{\mathcal{D}}
\def\cB{\mathcal{B}}
\def\cA{\mathcal{A}}
\def\F{\mathcal{F}}

\def\E{\mathcal{E}}
\def\G{\mathcal{G}}

\def\X{\mathcal{X}}
\def\L{\mathcal{L}}
\def\T{\mathcal{T}}

\def\cM{\mathcal{M}}
\def\cV{\mathcal{V}}
\def\cW{\mathcal{W}}
\def\cR{\mathcal{R}}
\def\rr{\overline{\mathcal{R}}}
\def\cZ{\mathcal{Z}}
\def\cU{\mathcal{U}}

\def\cC{\mathcal{C}}
\def\H{\mathcal{H}}

\def\Pic0{{\rm Pic}^0(X)}

\def\mm{\overline{\mathcal{M}}}

\def\dd2{\overline{\mathfrak{D}}^{\mathrm{rk}2}}
\def\cd2{\mathfrak{D}^{\mathrm{rk}2}}

\begin{document}
\title{Non-abelian Brill-Noether divisors and the Kodaira dimension of $\mm_{19}$ and $\mm_{20}$}
\author[G. Farkas]{Gavril Farkas}

\address{Humboldt-Universit\"at zu Berlin, Institut f\"ur Mathematik,  Unter den Linden 6
\hfill \newline\texttt{}
 \indent 10099 Berlin, Germany} \email{{\tt farkas@math.hu-berlin.de}}

\begin{abstract}
By computing the class of  a non-abelian Brill--Noether divisor, we establish that $\mm_{19}$ is of general type. This is the smallest genus for which such a  result is known. A variation of this construction also shows that both $\mm_{20}$ and $\mm_{21}$ are of general type. We then compute the class of the Mukai-Petri divisor on $\mm_{16}$ and as application we show that the moduli space $\rr_{16}$ of stable Prym curves of genus $16$ is of general type. 
\end{abstract}
\maketitle

Severi \cite{Sev}  after proving that the moduli space $\cM_g$  of  curves of genus $g$ is unirational for $g\leq 10$, conjectured that such a result holds for every genus. In a series of landmark papers \cite{HM}, \cite{H}, \cite{EH2}, Harris, Mumford and Eisenbud disproved this conjecture and showed that the moduli space  $\mm_g$ of stable curves of genus $g$ is of general type for $g\geq 24$. Much more recently, it has been showed in \cite{FJP}  that both moduli spaces $\mm_{22}$ and $\mm_{23}$ are of general type. On the other hand, it is known that $\mm_g$ is unirational for $g\leq 14$, see  \cite{Ser}, \cite{CR1}, \cite{CR2}, \cite{Ve} and rationally connected for $g=15$, see \cite{BV}. Finally, $\mm_{16}$ is known to be uniruled \cite{FV}. Therefore the Kodaira dimension of $\mm_g$ remained unknown in the range $17\leq g\leq 21$. Our main result is the following:

\begin{introtheorem}\label{thm:main}
The moduli space $\mm_{19}$  is of general type.
\end{introtheorem}

As pointed out by Harris and Mumford \cite{HM} the question of determining the Kodaira dimension of $\mm_g$ for a given genus can be reformulated in terms of slopes of effective divisors on the moduli space. If $\mm_g\setminus \cM_g=\Delta_0\cup \ldots \cup \Delta_{\lfloor \frac{g}{2}\rfloor}$ is the boundary divisor, we recall that the \emph{slope} of an effective divisor $D$ on $\mm_g$ not containing any of the boundary divisors $\Delta_i$ in its support is defined as the quantity $s(D):=a/\mathrm{min}_i\ b_i$, where $[D]=a\lambda-b_0\delta_0-\cdots -b_{\lfloor \frac{g}{2}\rfloor} \delta_{\lfloor \frac{g}{2}\rfloor}\in CH^1(\mm_g)$. Here $\lambda$ is the Hodge class and $\delta_i=[\Delta_i]$, for $i=0, \ldots, \lfloor \frac{g}{2}\rfloor$ are the corresponding boundary classes.

\vskip 3pt

It has been shown in \cite{FP}, that if $D$ is an effective divisor on $\mm_g$ such that $s(D)<6+\frac{12}{g+1}$, then necessarily $D$ has to contain the locus $\mathcal{K}_g$ consisting of those curves $[C]\in \cM_g$ which lie on a $K3$ surface. Instances of such divisors are given by the \emph{Koszul divisors} consisting of those curves $[C]\in \cM_g$ for which a certain \emph{special} linear system $L\in W^r_d(C)$ possesses an unexpected syzygy, see \cite{F2}, \cite{F3} for the case when the Brill-Noether number of $L$ is equal to zero, respectively \cite{FJP} for the more challenging case when the Brill-Noether number in question is positive. 

\vskip 3pt

In this paper we pursue a different road and consider \emph{non-abelian Brill-Noether divisors} of rank $2$ involving stable vector bundles with canonical determinant and having a prescribed number of sections. There is a clear connection between these two approaches. A rank $2$ vector bundle with canonical determinant on a curve $C$ can be expressed as an extension of line bundles and the condition that it has many sections translates into a syzygetic condition involving these line bundles. The two constructions turn out to be equivalent on $\mm_{10}$, as explained in \cite[Theorem 1.7]{FP}, when the $K3$ divisor $\mathcal{K}_{10}$ is simultaneously a non-abelian Brill-Noether divisor  and a Koszul divisor. For higher $g$ however, these two constructions diverge.

\vskip 4pt

For a smooth curve $C$ of genus $g$, let $SU_C(2,\omega)$ be the moduli space of equivalence classes of semistable rank $2$ vector bundles $E$ on $C$ with $\mbox{det}(E)\cong \omega_C$.  For $k\geq 0$, the non-abelian Brill-Noether variety
\[
SU_C(2,\omega, k):=\Bigl\{E\in SU_C(2, \omega): h^0(C,E)\geq k\Bigr\}
\]
is a Lagrangian degeneracy locus and each component of $SU_C(2,\omega, k)$ has dimension at least $\beta(2,g,k):=3g-3-{k+1\choose 2}$, see \cite{Mu}, \cite{BF}. The deformation theory of such vector bundles $E$ is controlled by the Mukai-Petri map 
\begin{equation}\label{eq:mp}
\mu_E\colon \mbox{Sym}^2 H^0(C,E)\longrightarrow H^0(C, \mbox{Sym}^2 E),
\end{equation}
in the sense that $T_{[E]}\bigl(SU_C(2,\omega,k)\bigr)\cong \bigl(\mbox{Im } \mu_E\bigr)^{\perp}$. Teixidor \cite[Theorem 1.1]{Te} showed that for a general curve $C$ the map $\mu_E$ is injective for every vector bundle $E\in SU_C(2,\omega)$. In particular, each component of $SU_C(2,\omega, k)$ has dimension precisely $\beta(2,g,k)$. By analogy with the rank one situation studied in detail in \cite{EH2} and \cite{EH3}, we may also expect that if $\beta(2,g,k)=-1$, that is, whenever $3g-2=\frac{k(k+1)}{2}$, the locus
$$\cd2_g:=\Bigl\{[C]\in\cM_g: SU_C(2,\omega, k)\neq \emptyset\Bigr\}$$
to be an effective  divisor on $\cM_g$. The first such case is when $g=10$ and $k=7$. In this case, as shown in \cite[Theorem 1.7]{FP}, the divisor  $\cd2_{10}$ coincides with the $K3$ divisor $\mathcal{K}_{10}$, which was the original counterexample to the Slope Conjecture \cite{HMo}. In general, due to the work of Mukai and Voisin \cite{Vo}, it is clear that $\mathcal{K}_g\subseteq \cd2_g$, in particular $\dd2_g$ has the potential to be a divisor of remarkably small slope. The aim of this paper is to confirm this expectation.

\vskip 5pt

We shall focus throughout on the next case, when $\beta(2, g,k)=-1$, that is,
\[g=19 \ \mbox{ and } \  k=10.\]
We state our main result:

\begin{introtheorem}\label{thm:m19}
The rank $2$ non-abelian Brill-Noether locus 
$$\cd2_{19}=\Bigl\{[C]\in \cM_{19}: SU_C(2,\omega_C,10)\neq \emptyset\Bigr\}$$ is an effective divisor on $\cM_{19}$ and the class of its closure in $\mm_{19}$ is given by
$$\bigl[\dd2_{19}\bigr]=845\lambda-132\delta_0-\sum_{i=1}^{9}b_i\delta_i\in CH^1(\mm_{19}).
$$
\end{introtheorem}
Using \cite[Theorem 1.1]{FP}, given these values for the $\lambda$ respectively the $\delta_0$-coefficients of $\bigl[\dd2_{19}\bigr]$, we obtain the inequalities $b_1\geq 739$  and $b_i\geq 1531-53i$ for $i=2, \ldots,9$. In particular $$s\bigl(\bigl[\dd2_{19}\bigr]\bigr)=\frac{845}{132}<\frac{13}{2}.$$ Therefore we can write down the following identity in $CH^1(\mm_{19})$
$$K_{\mm_{19}}=\frac{1}{66}\bigl[\dd2_{19}\bigr]+\frac{13}{66}\lambda+\bigl(\mbox{effective combination of } \delta_2, \ldots, \delta_9\bigr),$$
which implies that $K_{\mm_{19}}$ is big, hence $\mm_{19}$ is of general type. This proves Theorem \ref{thm:main}.

\vskip 6pt

\subsection{The Kodaira dimension of $\mm_{20}$.} A variation of Theorem \ref{thm:main} shows that $\mm_{20}$ (and virtually $\mm_{21}$ as well) are  of general type. The strategy is reminiscent of the approach of Eisenbud and Harris \cite{EH2} for showing that $\mm_g$ is of general type in the case when $g+1$ is prime and therefore there can be no Brill-Noether divisor on $\mm_g$. In this case, necessarily $g=2k$ and one considers the generically finite Hurwitz cover
$$\sigma\colon \overline{\H}_{2k,k+1}\longrightarrow \mm_{2k}$$
classifying degree $k+1$ admissible covers of rational curves and computes the class of the Gieseker-Petri divisor $\overline{\mathcal{GP}}^1_{2k,k+1}$ defined as the closure in $\mm_{2k}$ of the branch map of $\sigma_{|\sigma^{-1}(\cM_{2k})}\colon \sigma^{-1}(\cM_{2k})\rightarrow \cM_{2k}$. In particular, on a partial compactification $\widetilde{\cM}_{2k}$ of $\cM_{2k}$ one has the formula for the closure $\widetilde{\mathcal{GP}}_{2k,k+1}^1$ of $\mathcal{GP}_{2k,k+1}^1$ 
\begin{equation}\label{eq:gp}
\bigl[\widetilde{\mathcal{GP}}_{2k,k+1}^1\bigr]=\sigma_*\Bigl(\sigma_*\bigl(c_1(\omega_{\sigma})\bigr)\Bigr)\in CH^1(\widetilde{\cM}_{2k}).
\end{equation}
As explained in both \cite{EH2} and \cite[Theorem 1.6]{F3}, the right hand side in (\ref{eq:gp}) is computed explicitly  via the method of test curves. We shall apply the same method for a minimal \emph{non-abelian Brill-Noether cover} of $\mm_g$.

\vskip 6pt  

We explain the strategy in genus $20$ and begin by considering a general curve $[C]\in \cM_{20}$. Using \cite{Te}, we obtain that the non-abelian Brill-Noether locus $SU_C(2,\omega,10)$ is  smooth of the expected dimension $2=\beta(2,20,10)$. Moreover,  each vector bundle $[E]\in SU_C(2,\omega,10)$ is stable and $h^0(C,E)=10$. 

We can find a partial compactification $\widetilde{\cM}_{20}\subseteq \mm_{20}$ parametrizing only smooth and irreducible $1$-nodal curves such that $\mbox{codim}(\cM_{20}\setminus \widetilde{\cM}_{20}, \cM_{20})\geq 2$ such that there exists a \emph{proper} morphism 
$$\sigma\colon \cB_{20,10}\longrightarrow \widetilde{\cM}_{20}$$
with the following properties:

\begin{enumerate}
\item For $[C]\in \widetilde{\cM}_{20}\cap \cM_{20}$, we have $\sigma^{-1}([C])=SU_C(2,\omega,10)$.
\item For each $[C]\in \widetilde{\cM}_{20}$, the fibre $\sigma^{-1}([C])$ consists of locally free sheaves  $E$ of rank $2$ on $C$ with $h^0(C,E)=10$ and $\mbox{det}(E)\cong \omega_C$. 
\end{enumerate}    

Denoting the universal curve by $\wp \colon \mathcal{C}_{20} \rightarrow \cB_{20,10}$, there exists a universal rank $2$ vector bundle $\E$ on $\cC_{20}$ such that $\mbox{det}(\E)\cong \omega_{\wp}$. We consider the  rank $10$ vector bundle
\begin{equation}\label{eq:v20}
\mathcal{V}_{20}:=\wp_*(\E),
\end{equation}
having fibres $\cV_{20|[C,E]}\cong H^0(C,E)$. We also introduce following \cite{FJP1} the  class
$$\gamma_{20}:=\wp_* c_2(\E)\in CH^1(\cB_{20,10}).$$
Via a Grothendieck-Riemann-Roch calculation, we find, see  \cite[Proposition 7.4]{FJP1}
$$c_1\bigl(\cV_{20}^{\vee}\bigr)=\frac{\gamma_{20}}{2}-\sigma^*(\lambda).$$

We can state now our main result in genus $20$:

\begin{introtheorem}\label{thm:thm1_20}
With the notation introduced above, the following hold:
\begin{enumerate}
\item $c_1(\omega_{\sigma})= 3c_1\bigl(\cV_{20}^\vee\bigr)+\sigma^*(7\lambda-\delta_0)$.
\item $\sigma_*\bigl(c_1^3(\omega_{\sigma})\bigr)$ is a pseudoeffective class on $\widetilde{\cM}_{20}$.
\item One has the following formula
$$\sigma_*\bigl(c_1^3(\omega_{\sigma})\bigr)=54\bigl(146939\lambda-22946 \delta_0)\in CH^1(\widetilde{\cM}_{20}).$$
\end{enumerate}
\end{introtheorem}

The second part of Theorem \ref{thm:thm1_20} is a relatively simple application of Viehweg's positivity theorem \cite{Vi}, see also \cite{PS} for a modern presentation well-suited to our purposes. Precisely, for each $m\geq 1$ the sheaf $\F_m:=f_*\bigl(\omega_f^{m}\bigr)$ is weakly positive in the sense of \cite{Vi}, therefore the Chern class $c_1(\F_m)$ of its determinant is pseudo-effective on $\widetilde{\cM}_{20}$. By a Grothendieck-Riemann-Roch calculation on $\sigma\colon \cB_{20,10}\rightarrow \widetilde{\cM}_{20}$, we obtain for $m\gg 1$ 
$$c_1\bigl(\F_m)=\frac{m^3}{6}\sigma_*\bigl(c_1^3(\omega_{\sigma})\bigr)+O\bigl(m^2\bigr),$$
thus, by passing to the limit, we find that $\sigma_*\bigl(c_1^3(\omega_{\sigma})\bigr)$ is a pseudo-effective class on $\widetilde{\cM}_{20}$.
\vskip 4pt

The third part of Theorem \ref{thm:thm1_20} is a test curve calculation closely related to those carried out in the proof of Theorem \ref{thm:m19}.  From (i), to determine $\sigma_*\bigl(c_1^3(\omega_{\sigma})\bigr)$ one needs to compute the following classes
$$\sigma_*(\gamma_{20}^3)\in CH^1(\widetilde{\cM}_{20}) \ \ \mbox{ and } \ \ \sigma_*(\gamma_{20}^2)\in CH^0(\widetilde{\cM}_{20}).$$

The slope of the class $\sigma_*\bigl(c_1^3(\omega_{\sigma})\bigr)$ being equal to $$\frac{146939}{22946}=6.403...<\frac{13}{2},$$ an immediate consequence of Theorem \ref{thm:thm1_20} is the following result:

\begin{introtheorem}\label{m20}
The moduli space $\mm_{20}$ is of general type.
\end{introtheorem}

Indeed, since a $\mathbb Q$-class of the form $s\ \lambda-\delta_0$ with $s<\frac{13}{2}$ is pseudo-effective on $\widetilde{\cM}_{20}$, it follows by using once more \cite{FP}  that there exist effective divisors of slope smaller than $\frac{13}{2}=s(K_{\mm_{20}})$ on $\mm_{20}$, that is, $K_{\mm_{20}}$ is big and therefore $\mm_{20}$ is of general type.

\vskip 4pt

The strategy described by Theorem \ref{thm:thm1_20} can also be applied on $\mm_{21}$, except that in this case the non-abelian Brill-Noether loci $SU_C(2,\omega, 10)$ is a $5$-fold. We can construct again a proper universal Brill-Noether locus $\sigma\colon \cB_{21,10}\rightarrow \widetilde{\cM}_{21}$, which in this case will necessarily  also parametrize non-locally free sheaves. In this case the pseudo-effective class one considers on $\widetilde{\cM}_{21}$ is $\sigma_*(c_1^6(\omega_{\sigma})\bigr)$ and one can show that 
$$ \sigma_*\bigl(c_1^6(\omega_{\sigma})\bigr)=4374\bigl(26512217\lambda-4134317 \delta_0)\in CH^1(\widetilde{\cM}_{21}).$$
Since $\frac{26512217}{4134317}=6.421...<\frac{13}{2}=s(K_{\mm_{21}}$,  it follows that $\mm_{21}$ is also of general type. For the moment this remains however a virtual calculation and it remains to be showed that the contribution coming from  non-locally rank $2$ sheaves does not influence the slope of the class $\sigma_*\bigl(c_1^6(\omega_{\sigma})\bigr)$, which we certainly expect to be the case. 

\vskip 5pt

\subsection{The non-abelian Brill-Noether divisor on $\mm_{16}$.} A simple application of this circle of ideas concerns the moduli space $\mm_{16}$. Recall that $\mm_{16}$ is known to be uniruled, see \cite{FV}. In this case, $\beta(2,16,9)=0$ and it is one of the main results of \cite{FV} that for a general curve $[C]\in \cM_{16}$ the non-abelian Brill-Noether locus $SU_C(2,\omega,9)$ consists of $11$ reduced points. It follows moreover that there exists a partial compactification $\widetilde{\cM}_{16}$ of $\cM_{16}$ equipped with a \emph{proper} morphism generically of degree $11$  
\begin{equation}\label{eq:sigma16}
\sigma\colon \cB_{16,9}\longrightarrow \widetilde{\cM}_{16}
\end{equation}
with the following properties:

\begin{enumerate}
\item For $[C]\in \widetilde{\cM}_{16}\cap \cM_{16}$, we have $\sigma^{-1}([C])=SU_C(2,\omega,9)$.
\item For each $[C]\in \widetilde{\cM}_{9}$, the fibre $\sigma^{-1}([C])$ consists of locally free sheaves  $E$ of rank $2$ on $C$ with $h^0(C,E)=9$ and $\mbox{det}(E)\cong \omega_C$. 
\end{enumerate}  
We introduce the universal curve $\wp \colon \mathcal{C}_{16} \rightarrow \cB_{16,9}$, the universal rank $2$ vector bundle $\E$ on $\cC_{16}$ such that $\mbox{det}(\E)\cong \omega_{\wp}$, then consider the  tautological rank $9$ vector bundle
\begin{equation}\label{eq:v20}
\mathcal{V}_{16}:=\wp_*(\E),
\end{equation} 
as well as the class $\gamma_{16}:=\wp_*c_2(\E)\in CH^1(\cB_{16,9}).$

\vskip 4pt

In this case the non-abelian Brill-Noether divisor to consider is the branch locus of the generically finite map (\ref{eq:sigma16}). The class of this divisor is then $\sigma_*\bigl(c_1(\omega_{\sigma}))\in CH^1\bigl(\widetilde{\cM}_{16})$. Using the description of the differential of the map $\sigma$ via the Mukai-Petri map $\mu_E$ defined in (\ref{eq:mp}), this divisor can also be realized as what we call the \emph{Mukai-Petri divisor}
$$\mathcal{MP}_{16}:=\Bigl\{[C]\in \cM_{16}: \exists E\in SU_C(2,\omega,9) \mbox{ with } \mu_E\colon \mathrm{Sym}^2 H^0(E)\stackrel{\ncong}\longrightarrow H^0(\mathrm{Sym}^2 E)\Bigr\}.$$ 
The fact that $\mathcal{MP}_{16}$ is a genuine divisor on $\cM_{16}$ follows from \cite{Te}.
We have the following result:

\begin{introtheorem}\label{thm:gen16}
The class of the closure of the Mukai-Petri divisor on $\mm_{16}$ is given by the formula:
$$\bigl[\overline{\mathcal{MP}}_{16}\bigr]=550 \lambda-84\delta_0-\sum_{i=1}^8 b_i\delta_i\in CH^1(\mm_{16}).$$
\end{introtheorem}

The proof of Theorem \ref{thm:gen16} boils down to determining the class $\sigma_*(\gamma_{16})\in CH^1(\widetilde{\cM}_{16})$. Indeed, the closure $\widetilde{\mathcal{MP}}_{16}$ inside $\widetilde{\cM}_{16}$ of the divisor $\mathcal{MP}_{16}$ can be realized as the pushforward under the map $\sigma$ introduced in (\ref{eq:sigma16}) of the degeneracy locus of the morphism 
$$\mu\colon \mathrm{Sym}^2 \wp_*(\E)\longrightarrow \wp_*(\mathrm{Sym}^2 \E)$$
between vector bundles of the same rank $45$ over $\cB_{16,9}$. The fibre of $\mu$ over a point $[C,E]\in \cB_{16,9}$ is the Mukai-Petri map $\mu_E$ introduced in (\ref{eq:mp}). 
Using \cite{FJP1}, we have the following formulas 
$$c_1\bigl(\wp_*\mathrm{Sym}^2 \E\bigr)=\sigma^*(15\lambda-\delta_0)-4\gamma_{16}, \ \ \mbox{ and } \ \ c_1\bigl(\mathrm{Sym}^2 \wp_*\E\bigl)=10c_1(\cV_{16})=10\sigma^*(\lambda)-5\gamma_{16},$$
therefore 
$$[\widetilde{\cM}_{16}]=c_1\bigl(\wp_*\mathrm{Sym}^2 \E\bigr)-c_1\bigl(\mathrm{Sym}^2 \wp_*\E\bigr)=11(5\lambda-\delta_0)+\sigma_*(\gamma_{16}).$$
We then show that $\sigma_*(\gamma_{16})=495\lambda-73\delta_0\in CH^1\bigl(\widetilde{\cM}_{16}\bigr)$. Substituting, we obtain Theorem \ref{thm:gen16}.

\vskip 4pt

An immediate application of Theorem \ref{thm:gen16} is the proof that $\rr_{16}$ is of general type. The Prym moduli space $\cR_g$ classifies pairs $[C, \eta]$, where $C$ is a smooth curve of genus $g$ and $\eta$ is a $2$-torsion point in $\mbox{Pic}^0(C)$. It has been used to parametrize moduli of abelian varieties via the Prym map $\cR_g\rightarrow \cA_{g-1}$. Denoting by $\rr_g$ the Deligne-Mumford compactification of $\cR_g$, it has been shown in \cite{FL}, \cite{FJP1} and \cite{Br} that $\rr_g$ is  of general type for every $g\geq 13$ but $g\neq 16$. The proof of this result in \cite{FL} in the even genus case relies on the failure locus of the Prym-Green Conjecture for Prym-canonical curves of genus $g$. Precisely, this is the locus 
$$\mathcal{Z}_g:=\Bigl\{[C,\eta]\in \cR_g: K_{{\frac{g}{2}-3,2}}(C,\omega_C\otimes \eta)\neq 0\Bigr\}.$$
However, the Prym-Green Conjecture is false in genus $16$, see \cite{CEFS} and \cite{CFVV}, therefore $\cZ_{16}$ is not a divisor on $\cR_{16}$ and the problem of computing the Kodaira dimesnion of $\cR_{16}$ remained open. We prove the following:

\begin{introtheorem}\label{thm:r16}
The Prym moduli space $\rr_{16}$ is a variety of general type.
\end{introtheorem}

The proof of Theorem \ref{thm:r16}  uses Theorem \ref{thm:gen16} and relies on using the \emph{universal theta divisor} on $\cR_{16}$ defined as the locus 
$$\Theta_{16}:=\Bigl\{[C,\eta]\in \cR_{16}: \exists E\in SU_C(2,\omega, 9) \ \mbox{ such that } H^0(C,E\otimes \eta)\neq 0\Bigr\}.$$
Since $\mu(E\otimes \eta)=g-1=15$, the condition $H^0(E\otimes \eta)\neq 0$ defines indeed a divisor on the moduli space.
We calculate the class $[\overline{\Theta}_{16}]$ of the closure of $\Theta_{16}$ inside $\rr_{16}$.

\begin{introtheorem}\label{thm:theta16}
The class of the closure of the universal theta divisor on $\rr_{16}$ is given by the formula
$$\bigl[\overline{\Theta}_{16}\bigr]=473\lambda-73\bigl(\delta_0'+\delta_0'')-\frac{281}{2}\delta_0^{\mathrm{ram}}-\sum_{i=1}^{15} \bigl(b_i\delta_i+b_{i:15-i}\delta_{i:15-i}\bigr)\in CH^1(\rr_{16}).$$
\end{introtheorem}

It is now immediate to deduce Theorem \ref{thm:r16} from Theorem \ref{thm:theta16}. Indeed, using the expression for the canonical class
$K_{\rr_g}$ computed in \cite{FL}, we can write the following identity
$$K_{\rr_{16}}=\frac{2}{73}\bigl[\overline{\Theta}_{16}\bigr]+\frac{3}{73}\lambda+\bigl(\mbox{positive combination of boundary divisors}\bigr),$$
therefore $K_{\rr_{16}}$ is big. Since it is also proved in \cite[Theorem 6.1]{FL} that pluricanonical forms on $\rr_g$ extend to any resolution of singularities of $\rr_g$, it thus follows that $\rr_{16}$ is of general type.


\vskip 6pt

\noindent {\small {\bf Acknowledgments:} The author was  supported by the Berlin Mathematics Research Center MATH+, by the Einstein Foundation Berlin and by the ERC Advanced Grant SYZYGY (grant No. 834172). 

\vskip 3pt

The author is grateful to A. Verra for many discussions during the last two decades related to this circle of ideas.

\vskip 4pt

The idea of using non-abelian Brill-Noether theory to obtain results about the birational geometry of $\mm_g$ has been proposed by the author around 2010 and put to use in several papers, for instance \cite{FP}, \cite{FJP1}, \cite{FV}. The results of this paper, in particular those in genus $19$, predate the AI age. The urgency to write them down greatly increased in recent months.}

\section{Twisted non-abelian Brill-Noether theory}

We set the ground for a calculation of the slope of the Brill-Noether divisors $\dd2_g$. We fix positive integers $g$ and $k$ such that 
\begin{equation}\label{eq:gk}
g=\frac{k(k+1)+4}{6}, \ \  \ \mbox{ where } \ k\equiv 1 \ \mathrm{mod}  \ 3,
\end{equation}
therefore $\beta(2,g,k)=-1$. Many of our calculation will take place on the boundary of the moduli space $\mm_g$. For that reason, we start with a smooth curve $C$ of genus $g-1$ and denote by $\mathfrak{Bun}_2(C)$ the Artin stack of all rank $2$ vector bundles on $C$ and by $U_C(2,d)$ the moduli space of semistable vector bundles of rank $2$ and degree $d$ on $C$.  We shall often work in a universal setting and consider the Artin stack $\mathfrak{Bun}_{2,g-1}^{2g-6}$ parametrizing  pairs $(C,V)$, where $C$ is a smooth curve of genus $g-1$ and $V$ is a rank two vector bundle on $C$ with $\mbox{deg}(V)=2g-6$. To such a vector bundle $V$ we can associate its \emph{Atiyah bundle} $\mbox{At}(V)$ of first order linear operators $\nabla\colon V\rightarrow V$. We then have an exact sequence 
$$0\longrightarrow \mbox{End}(V) \longrightarrow \mathrm{At}(V) \stackrel{\sigma}\longrightarrow T_C\longrightarrow 0$$
and a standard identification $T_{[C,V]}\bigl(\mathfrak{Bun}_{2,g-1}^{2g-6}\bigr) \cong H^1(C, \mathrm{At}(V))$. Furthermore, the differential of the forgetful map 
$\mathfrak{Bun}_{2,g-1}^{2g-6}\rightarrow \cM_{g-1}$ can be identified with the map 
$$H^1(\sigma)\colon H^1(C, \mathrm{At}(V))\longrightarrow H^1(C,T_C).$$  
Note that we also a  pairing $H^1(C,\mathrm{At}(V))\otimes H^0(C,V)\rightarrow H^1(C,V)$ obtained by evaluation of sections.

\vskip 4pt

\begin{definition}\label{def:Ag} We denote by $\cN_{g-1}$ the stack of triples $(C,D,V)$, where $V$ is a stable vector bundle of rank $2$ on a smooth curve $C$ of genus $g-1$ such that $\mbox{det}(V)=\omega_C(-D)$, where $D=x+y\in C_2$. We denote by $\cN_{C}$ the fibre over the point $[C]\in \cM_{g-1}$ of the forgetful map $\cN_{g-1}\rightarrow \cM_{g-1}$.
\end{definition}

When $[D,V]\in \cN_C$, we set $F:=V(D)$, thus $\mbox{det}(F)=\omega_C(D)$. This notation will be retained throughout the paper.

\vskip 3pt

We  have a natural sheaf morphism $\mathrm{At}(V)\rightarrow \OO_C(D)$ and an identification 
$$T_{[C,D,V]}\bigl(\cN_{g-1}\bigr)\cong \mathrm{Ker}\Bigl\{H^1(C, \mathrm{At}(V))\longrightarrow H^1(C,\OO_C(D))\Bigr\}.$$ 

\vskip 3pt

We consider the locus of pairs
\begin{equation}\label{eq:bn_pairs}
\T_C:=\Bigl\{[V,D]: F \in U_C(2,2g-6), \  \ D\in C_{2}, \ \ \mbox{det}(V)\cong \omega_C(-D), \ \ h^0(C,V)\geq k-2 \Bigr\}.
\end{equation} 
For $[V,D]\in \T_C$ as above, we have $V(D)\cong V^{\vee}\otimes \omega_C$. From Riemann-Roch, we obtain therefore $h^0(C,V(D))=h^0(C,V)+2\geq k$. We also have a natural inclusion 
$H^0(C, \omega_C(-D)) \subseteq H^0(C, \omega_C)\subseteq H^0\bigl(C, \mbox{End}(V)\otimes \omega_C\bigr)$. The usual Petri map given by multiplication of global sections 
\begin{equation}\label{eq:Petri_classic}
\mathfrak{pe}_V\colon H^0(C,V)\otimes H^0(C, V^{\vee}\otimes \omega_C) \longrightarrow H^0(C, \mathrm{End}(V)\otimes \omega_C)
\end{equation}
displays some symmetry and has the subspace $\bigwedge^2 H^0(C,V)$ as an obvious kernel and gives rise therefore  to the  \emph{twisted Petri map} also considered in \cite{FV}
\begin{equation}\label{eq:twisted}
\mu_{V,D}\colon \frac{H^0(C,V)\otimes H^0(C, V(D))}{\bigwedge^2 H^0(C,V)}\longrightarrow \frac{H^0\bigl(C, \mathrm{End}(V)\otimes \omega_C\bigr)}{H^0(C, \omega_C(-D))}.
\end{equation}

\vskip 4pt

Working globally, we denote by $\T\subseteq \cN_{g-1}$ the substack parametrizing triples $(C,V, D)$ such that $h^0(C,V)\geq k-2$. We have a surjective forgetful map $\T\rightarrow \cM_g$ and the fibre over $[C]\in \cM_g$ is precisely the variety $\T_C$ introduced via (\ref{eq:bn_pairs}). Furthermore, we have the canonical identification 
\begin{equation}\label{eq:ident4}
T_{[C,V,D]}(\T)\cong \mbox{Ker}\Bigl\{H^1(C, \mathrm{At}(C))\longrightarrow H^1(C,\OO_C(D))\oplus \mathrm{Hom}\bigl(H^0(C,V), H^1(C,V)\bigr)\Bigr\}.
\end{equation}
In this description, the first map controls the determinant, whereas the second map ensures that the $k-2$ global sections of $V$ extend in any deformation of $V$.

\begin{proposition}\label{prop:twisted_bn} 
Each component of $\T_C$ has dimension at least $1$. Moreover, $\T_C$ is smooth of dimension one at the point $[V, D]$ if $\mu_{V,D}$ is injective.
\end{proposition}
\begin{proof}
This is essentially proved in \cite[Proposition 4.1]{FV}, relying also on \cite[Corollary 1.2]{Oss}. Recall that the deformations of  the vector bundle $V$ are parametrized by the vector space $H^1(C, \mbox{End}(V))\cong H^0(C, \omega_C\otimes \mbox{End}(V))^{\vee}$. The deformations of $V$ whose determinant is $\omega_C(-D)$ are parametrized  by the following subspace  
$$\Bigl\{v\in H^1(C, \mathrm{End}(F)): \mathrm{tr}(v)\in \mbox{Im}\{H^0(\OO_D(D))\rightarrow H^1(C, \OO_C)\}\Bigr\},$$ where we identify $H^0(\OO_D(D))$ with the tangent space of the symmetric product $C_2$ of $C$. As explained in \cite{FV}, we find the identification 
$$T_{[V,D]}^{\vee}\bigl(\T_C\bigr) \cong \mathrm{Coker}\bigl(\mu_{V,D}).$$
The fact that the expected dimension of $\T_C$ is equal to one follows by comparing the dimensions  of the source and target of the map $\mu_{V,D}$. Precisely, we have
$$\mbox{dim} \frac{H^0(\omega_C\otimes \mathrm{End}(V))}{H^0(\omega_C(-D))}=3g-4, \ \mbox{  } \mbox{dim}\frac{H^0(V)\otimes H^0(V(D))}{\bigwedge^2 H^0(V)}=k(k-2)-{k-2\choose 2}=3g-5,$$
where we have used the relation (\ref{eq:gk}).    
\end{proof} 

We now show that under suitable generality assumptions, $\T_C$ is indeed a smooth curve.

\begin{proposition}\label{prop:smooth_twisted}
We fix $g$ and $k$ as in (\ref{eq:gk}) with $k\geq 7$. If $C$ is a general curve of genus $g-1$, then for every pair $[V,D] \in \T_C$, both $V$ and $V(D)$ are stable vector bundles, $h^0(C,V)=k-2$ and $h^0(C, V(D))=k$.    
\end{proposition}
\begin{proof}
We show that $V$ is a stable bundle, the proof for $F=V(D)$ being similar. Suppose $A$ is a destablizing line bundle of $V$, therefore we have an exact sequence
$$0\longrightarrow A\longrightarrow V\longrightarrow \omega_C\otimes A^{\vee}(-x-y)\longrightarrow 0,$$
where $h^0(C,A)=t$ and $\mbox{deg}(A)\geq g-3$. Since $C$ may be assumed to verify the Brill-Noether theorem, we obtain the inequality $\rho(g-1,t-1, \mathrm{deg}(A))\geq 0$. On the other hand, $k\leq h^0(C,V)\leq h^0(C,A)+h^0\bigl(C, \omega_C\otimes A^{\vee}(-x-y)\bigr)$, which leads to an immediate contradiction with the formula (\ref{eq:gk}). 

\vskip 4pt

To prove that $h^0(C,V)=k-2$, we use the main result of \cite{Te}. Given any semistable vector bundle $G$ of rank $2$ on $C$ with $\mbox{det}(G)\cong \omega_C$, since the Petri map $\mu_G\colon \mathrm{Sym}^2 H^0(C,G)\rightarrow H^0(C, \mbox{Sym}^2 G)$ is injective, it follows that $h^0(C,G)\leq k-1$. We assume that $D=x+y$, with $x\neq y$, the case when $x=y$ being quite similar. We choose a general section $s\in H^0(C,F)\setminus H^0(C,V)$ such that $s$ generates a $1$-dimensional subspace of $F_{|x+y}$ and we let $G$ be the inverse of this subbundle under the map $F\rightarrow F_{|x}\oplus F_{|y}$. Then $\mbox{det}(G)\cong \omega_C$, hence $k-1\geq h^0(C,G)=h^0(C,V)+1$, therefore $h^0(C,V)=k-2$ and hence $h^0(C,F)=k$. 
\end{proof}

\subsection{Gaussian maps for rank $2$ vector bundles}
Given a rank $2$ vector bundle $F$ on a smooth curve $C$, we denote, as usual by $\mu_F\colon \mbox{Sym}^2 H^0(C,F)\rightarrow H^0(C, \mathrm{Sym}^2 F)$ the multiplication map and, following \cite[p. 224]{Pa}, we introduce the \emph{Gaussian map}
\begin{equation}\label{eq:gaussian}
\gamma_F\colon \mbox{Ker}(\mu_F)\longrightarrow H^0\bigl(C, \bigwedge^2 V\otimes \omega_C\bigr),  \ \ \gamma\bigl(\sum_i s_i\otimes t_i):=\sum_i\bigl(s_i\wedge dt_i+t_i\wedge ds_i\bigr),
\end{equation} 
where $s_i,t_i\in H^0(C,F)$ such that $\sum_i s_i\cdot t_i=0\in H^0(C, \mathrm{Sym}^2 F)$. 

\begin{theorem}\label{prop:gaussian_inj}
Let $[C]\in \cM_{18} $ be a general curve. Then the Gaussian map $\gamma_{V(D)}$ is injective for every $[V,D]\in \T_C$.
\end{theorem}

Assuming Theorem \ref{prop:gaussian_inj} for the time being, we obtain the following result, which will turn out to be essential for our investigation.

\begin{theorem}\label{thm:trans1}
Let $C$ be a general curve of genus $18$. Then $\T_C$ is a smooth projective curve.
\end{theorem}
\begin{proof}
It suffices to prove that for all $[D,V]\in \T_C$, the twisted Petri map $\mu_{V,D}$ is injective. We let $D=x+y\in C_2$ and
set $F:=V(D)$. Using Proposition \ref{prop:smooth_twisted}, we may assume that $h^0(C,F)=10$, $h^0(C,V)=8$ and $h^0(C,V(-D))=4$. We shall show that 
\begin{equation}\label{eq:gaussian2}
\mbox{Ker}(\mu_{V,D})\subseteq \mbox{Ker}(\gamma_F). 
\end{equation}
From (\ref{eq:gaussian2}), the conclusion will then follow, by applying Proposition \ref{prop:gaussian_inj}. 

\vskip 4pt

In order to prove (\ref{eq:gaussian2}), we start with an element $0\neq \rho\in H^0(C,V)\otimes H^0(C,F)$ such that $\mu_{V,D}(\overline{\rho})=0$. Then we can write $\rho=q+s_1\otimes t_1+s_2\otimes t_2$, where $q\in \mbox{Sym}^2 H^0(C,V)$, $s_1,s_2\in H^0(C,V(-D))$ and $t_1,t_2\in H^0(C,F)$ such that 
$$\mu_V(q)+s_1\cdot t_1+s_2\cdot t_2=0\in H^0(C, \mathrm{Sym}^2 F).$$
First we observe that $s_1$ and $s_2$ must be linearly independent section. Indeed, otherwise, by performing if necessary a linear change of coordinates, we may assume $s_2=0$ and we have $\mu_V(q)+s_1\cdot t_1=0\in H^0(C, \mathrm{Sym}^2 F)$. We can then consider an elementary transformation on $C$ at the pints $x$ and $y$  and construct a vector bundle $V\subseteq G\subseteq F$ such that $H^0(C,G)\cong H^0(C,V)\oplus \langle t_1\rangle \subseteq H^0(C,F)$ and moreover $\mbox{det}(G)\cong \omega_C$. Then $\rho\in \mbox{Sym}^2 H^0(C,G)$ and we obtain that $\mu_G(\rho)=0$, thus contradicting \cite[Theorem 1.1]{Te}.  

\vskip 4pt

\end{proof}


\section{Injective gaussians on general curves of genus $18$}

In this Section we prove Proposition \ref{prop:gaussian_inj}. We actually establish a stronger statement and begin by  recalling that for a rank $2$ vector bundle $F$ on a curve $C$, we have denoted its Gaussian map  by $\gamma_F\colon \mathrm{Ker}(\mu_F)\rightarrow H^0(C, \mbox{det}(F)\otimes \omega_C)$.
For an element $\rho\in \mbox{Sym}^2 H^0(C,F)$ we can talk, as usual, of its rank as the rank of the corresponding tensor. With this preparation, we have the following result:

\begin{theorem}\label{thm:gaussian2}
Let $C$ be a general curve of genus $18$. Then for every semistable vector bundle $F$ on $C$ of rank $2$ and $\mathrm{deg}(F)=36$, every element 
$0\neq \rho \in \mathrm{Ker}(\gamma_F)$, has rank at least $11$. 
\end{theorem}

\vskip 3pt

The proof of Theorem \ref{thm:gaussian2} uses the degeneration techniques for higher rank vector bundles pioneered by Teixidor \cite{Te},  and  which, in turn, go back to the proof of the Gieseker-Petri theorem by Eisenbud and Harris \cite{EH1}. We also refer to \cite{F1} for application of these techniques to Gaussian maps of line bundles on general curves. We start by setting some notation. For a smooth projective curve $C$ and a point $p\in C$, we stratify the space of global sections of a rank $2$ vector bundle $F$ on $C$ by their orders of vanishing at $p$, that is, we introduce the flag
$$\mathcal{F}^{\bullet}_p H^0(C,F): H^0(C, F)\supseteq \cdots \supseteq H^0\bigl(C, F(-ap)\bigr)\supseteq H^0\bigl(C, F(-(a+1)p\bigr)\supseteq \cdots. $$
We have an injection for the corresponding $a$-th graded piece 
\begin{equation}\label{eq:graded_piece1}
\mathrm{gr}_p^a H^0(F):=H^0\bigl(C, F(-ap)\bigr)/H^0\bigl(C, F(-(a+1)p\bigr)\hookrightarrow F(-ap)_{|p}\cong F_{|p}\otimes \bigl(T_p(C)^{\vee}\bigr)^{\otimes a}.
\end{equation}
By choosing a local coordinate $z$ on $C$ around the point $p$, the cotangent space $T_p(C)^{\vee}$ has the preferred generator $dz$, in which case we have an injection $\mathrm{gr}_p^a H^0(C,F)\hookrightarrow F_{|p}$. We also set, as usual,
$$\mathrm{gr}_p H^0(C,F):=\bigoplus_{a\geq 0} \mathrm{gr}_p^a H^0(C, F).$$
We have an induced filtration on $\mbox{Sym}^2 H^0(C,F)$ with graded pieces
$$\mathcal{F}^r_p \mbox{Sym}^2 H^0(C,F):=\sum_{a+b=r} H^0\bigl(C, F(-ap)\bigr)\cdot H^0\bigl(C,F(-bp)\bigr)\subseteq \mbox{Sym}^2 H^0(C,F).$$
Note that one has the canonical isomorphism of graded vector spaces
$$\mathrm{gr}_p \mbox{Sym}^2 H^0(C,F)\cong  \mbox{Sym}^2\bigl(\mathrm{gr}_p H^0(C,F)\bigr).$$

\begin{definition}\label{def:van_ord}
Given $C,F$ and $p\in C$ as above, we define the order $\mbox{ord}_p(\rho)$ of an element $0\neq \rho\in \mbox{Sym}^2 H^0(C,F)$ as the following quantity
$$\mathrm{ord}_p(\rho):=\mathrm{max}\Bigl\{r\geq 0: \rho \in \mathcal{F}^r_p \mathrm{Sym}^2H^0(C,F)\Bigr\}.$$
\end{definition}
In the spirit of \cite{EH1}, we can reformulate this definition in terms of vanishing sequences at $p$ as follows. By choosing a basis $(s_1, \ldots, s_n)$ of $H^0(C,F)$ \emph{adapted} to the vanishing orders at $p$, that is, satisfying the property 
\begin{equation}\label{eq:adapted0}
H^0(C,F(-kp))=\bigl\langle s_i:\mbox{ord}_p(s_i)\geq k\bigr\rangle
\end{equation} 
for every $k\in \mathbb Z_{\geq 0}$, and we write $\rho=\sum_{i\leq j} c_{ij}s_i\cdot s_j$ in this basis, then 
\begin{equation}\label{eq:adapted}
\mbox{ord}_p(\rho)=\mbox{min}_{c_{ij}\neq 0}\bigl\{\mbox{ord}_p(s_i)+\mbox{ord}_p(s_j)\bigr\}.
\end{equation} 
We now introduce the notion of \emph{initial form} of an element $\rho\in \mbox{Sym}^2 H^0(C,F)$, by retaining the terms of highest order at a given point. We retain the terminology of (\ref{eq:adapted}).

\begin{definition}\label{def:initial_form}
Given an element $0\neq \rho\in \mathrm{Sym}^2 H^0(C,F)$ with $\mbox{ord}_p(\rho)=r$, we define its initial term at $p$, by setting
$$\mathrm{in}_p(\rho):=\sum_{\mathrm{ord}_p(s_i)+\mathrm{ord}_p(s_j)=r} c_{ij}\ \overline{s}_i\cdot \overline{s}_j\in \frac{\mathcal{F}_p^r\ \mathrm{Sym}^2 H^0(C,F)}{\mathcal{F}_p^{r+1}\ \mathrm{Sym}^2 H^0(C,F)}\cong \bigl(\mbox{Sym}^2 \mathrm{gr}_p H^0(C,F)\bigr)_p.$$
We say that the initial term $\mathrm{in}_p(\rho)$ is \emph{supported on a line} if there exists a one-dimensional subspace $\ell \subseteq F_{|p}$ such that 
$$\mathrm{in}_p(\rho)\in \mathrm{Sym}^2 \Bigl(\bigoplus_{a\geq 0} \frac{H^0(C, F(-ap))}{H^0(C,F(-(a+1)p))}\cap \ell\Bigr).$$
\end{definition}  
By choosing a local coordinate $z$ on $C$ around $p$, we then observe that the initial term $\mathrm{in}_p(\rho)$ is supported on the line $\ell \subseteq F_{|p}$, if one can write 
$\mathrm{in}_p(\rho)=\sum_j \overline{\sigma}_j\cdot \overline{\tau}_j$, where $\sigma_j, \tau_j\in H^0(C,F)$ are sections such that $\mbox{ord}_p(\sigma_j)+\mbox{ord}_p(\tau_j)=r$ and with 
$$\frac{\sigma_j}{z^{\mathrm{ord}_p(\sigma_j)}}\ _{\bigl |p}\in \ell \ \ \mbox{ and } \ \ \frac{\tau_j}{z^{\mathrm{ord}_p(\tau_j)}}\ _{\bigl |p}\in \ell.$$
Clearly, the property of the initial term of $\rho$ of being supported on a line is independent of the choice of a local coordinate around $p$.

\vskip 3pt

The following result may look at first sight technical, but it plays an essential role in the proof by degeneration to a chain of elliptic curves of Theorem \ref{thm:gaussian2} and therefore in the proof of Theorem \ref{thm:main}.

\begin{proposition}\label{prop:elliptic1}
We fix a general two pointed elliptic curve $[J, p,q]\in \cM_{1,2}$. Then for every stable rank $2$ vector bundle $F$ on $J$ of odd degree, for every element $0\neq \rho\in \mathrm{Ker}(\gamma_F)$ with $\mathrm{rk}(\rho)\leq 10$, we have 
$$\mathrm{ord}_p(\rho)+\mathrm{ord}_q(\rho)\leq \mathrm{deg}(F)-2.$$
Moreover, if $\mathrm{in}_p(\rho)$ is supported on a line of $F_{|p}$, then the above inequality is strict.
\end{proposition}

\begin{proof}
 We pick  a stable rank $2$ vector bundle $F$ on $J$ with $\mbox{deg}(F)=2a+1$. By Riemann-Roch, $h^0(J,F)=2a+1$. First we construct a distinguished basis $(x_0, \ldots, x_a, y_0, \ldots, y_{a-1})$ of $H^0(J,F)$ such that 
\begin{equation}\label{eq:van_orders1}
\mbox{ord}_p(x_k)=k, \ \mbox{ ord}_q(x_k)=a-k, \ \mbox{ ord}_p(y_k)=k  \ \mbox{ and } \mbox{ ord}_q(y_k)=a-k-1,
\end{equation}
for all relevant $k$. Observe that since $F(-k\cdot p-(a-k)\cdot q)$ is a stable vector bundle of degree $1$ on $J$, we have $h^0\bigl(J, F(-kp-(a-k)q)\bigr)=1$ and we denote by $x_k$ a generator of this vector space. From the stability of $F$, we immediately obtain that 
$\mbox{ord}_p(x_k)=k$ and $\mbox{ord}_q(x_k)=a-k$. 

\vskip 3pt

Next we observe that for $k=0, \ldots, a-1$, the space  $H^0\bigl(J, F(-kp-(a-k-1)q)\bigr)$ is $3$-dimensional and already contains the linearly independent sections $x_k$ and  $x_{k+1}$. We choose a complementary section $y_k\in H^0\bigl(J, F(-kp-(a-1-k)q)\bigr)\setminus \bigl \langle x_k, x_{k+1}\bigr \rangle$. Then it is easy to see that $\mbox{ord}_p(y_k)=k$ and $\mbox{ord}_k(y_k)=a-1-k$. It is now standard to shown that the basis we constructed is adapted to the vanishing orders at both points $p$ and $q$ in the sense of (\ref{eq:adapted0}). In particular, given any element 
\begin{equation}\label{eq:basis_expansion}
\rho=\sum_{k\leq \ell} a_{k\ell}\ x_k x_{\ell}+\sum_{k=0}^a\sum_{\ell=0}^{a-1} b_{k\ell}\ x_k y_{\ell}+\sum_{k\leq \ell} c_{k\ell}\ y_k y_{\ell}\in \mbox{Ker}(\gamma_F),
\end{equation}
its order at both $p$ and $q$ can be directly computed in this distinguished basis. In particular, by comparing with (\ref{eq:van_orders1}), we immediately obtain the inequality
$$\mbox{ord}_p(\rho)+\mbox{ord}_q(\rho)\leq 2a.$$

We have to rule out the case $\mbox{ord}_p(\rho)+\mbox{ord}_q(\rho)=2a$. Assuming this to be the case, by using (\ref{eq:van_orders1}), we immediately see that no monomial $x_k y_{\ell}$ or $y_k y_{\ell}$ can appear in the expression (\ref{eq:basis_expansion}). Therefore, setting $v:=\mbox{ord}_p(\rho)$, we can write
$\rho=\sum_{k+\ell=v} a_{k\ell}\ x_k  x_{\ell}$.
Since $\mbox{rk}(\rho)\leq 10$, at most $5$ monomials $x_k x_{\ell}$ appear in the expression of $\rho$ and we write
$$\rho=a_1\ x_{k_1} x_{\ell_1}+\cdots+a_5\ x_{k_5} x_{\ell_5}\in \mathrm{Sym}^2 H^0(J,F),$$
where $\ell_i\leq k_i\leq a$ and $k_i+\ell_i=v$, for $i=1, \ldots, 5$. Note that
$$\gamma_F(\rho)=\sum_{i=1}^5 a_i\bigl(x_{k_i}\wedge dx_{\ell_i}+x_{\ell_i}\wedge dx_{k_i}\bigr)\in H^0\bigl(J, \omega_J\otimes \mathrm{det}(F)\bigr)=H^0\bigl(J,\mathrm{det}(F)\bigr),$$
and, moreover,  $\mbox{ord}_p\bigl(\gamma_F(\rho)\bigr)\geq v-1$ and $\mbox{ord}_q\bigl(\gamma_F(\rho)\bigr)\geq 2a-v-1$. 

\vskip 3pt

At this point we choose an explicit realization $J=\mathbb C/\mathbb Z+\tau \mathbb Z$, where $\tau\in \mathbb C$ satisfies $\mbox{Im}(\tau)>0$ and we represent sections of vector bundles on $J$ via theta functions and point to \cite[\S 3-5]{Mum} for a general reference.  We denote points on $J$ and on its universal cover by the same symbol. We set $q=0$ and $n_i:=\ell_i-k_i\geq 0$, for $i=1, \ldots, 5$. We have a unique point $b\in J$ such that $\mbox{det}(F)\cong \OO_J(2a\cdot q+b)$. If $r=b-v\cdot p\in J$ (with respect to the group law of $J$), then we choose a section $H\in H^0(J, \mathrm{det}(F))$ such that $\mbox{div}(H)=v\cdot p+(2a-v)\cdot q+r$.

\vskip 3pt

We introduce the classical theta function with characteristics 
$\bigl[\begin{smallmatrix}\alpha\\ \beta\end{smallmatrix}\bigr]$ by
\[
\vartheta\begin{bmatrix}\alpha\\ \beta\end{bmatrix}(z,\tau)
:=\sum_{n\in\mathbb Z}
\exp\!\left(\pi i(n+\alpha)^2\tau
       +2\pi i(n+\alpha)(z+\beta)\right).
\]

\noindent
For the four half-integral characteristics we use the notation
\[
\vartheta_1=\vartheta\begin{bmatrix}\tfrac12\\ \tfrac12\end{bmatrix},\ 
\vartheta_2=\vartheta\begin{bmatrix}\tfrac12\\ 0\end{bmatrix},\ 
\vartheta_3=\vartheta\begin{bmatrix}0\\ 0\end{bmatrix}\ \mbox{ and }
\vartheta_4=\vartheta\begin{bmatrix}0\\ \tfrac12\end{bmatrix}.
\]

Furthermore, the stable rank $2$ vector bundle $F_0$ on $J$ with $\mbox{det}(F_0)\cong \OO_J(q)$ has the following distinguished section 
$$V(z):=
\begin{pmatrix}
\vartheta_3(z,2\tau)\\[3pt]
\vartheta_2(z,2\tau)
\end{pmatrix}
$$

The sections $x_k\in H^0(J,F)$ we have constructed can be represented explicitly as 
$$x_k(z)=\vartheta_1(z-p)^k \vartheta_1(u)^{a-k} V(z+2k\cdot p-b),$$
where we observe that $\vartheta(z-p)^k\in H^0(J, \OO_J(kp))$, $\vartheta_1(z)^{a-k}\in H^0(J, \OO_J((a-k)q))$, while 
$V(z+2k\cdot p-b)\in H^0(J, F(-kp-(a-k)q))$. By direct calculation, we obtain the following equivalence
$$\mu_F(\rho)=0\Longleftrightarrow \sum_{i=1}^5 a_i\vartheta_2\bigl(n_i p\bigr)= \sum_{i=1}^5 a_i\vartheta_3\bigl(n_i p\bigr)
=\sum_{i=1}^5 a_i\vartheta_4\bigl(n_i  p\bigr)=0.$$ 
By direct calculation, for every $\rho\in \mbox{Ker}(\mu_F)$ as above, we have 
$$\frac{\gamma_F(\rho)}{H}=\sum_{i=1}^5 a_i n_i \vartheta_1(n_p p)\cdot \frac{d\mathrm{log}\vartheta_1(z-p)}{\vartheta_1(z)}+\sum_{i=1}^5 a_i\vartheta_1'(n_i p)dz.$$
The conclusion now follows, once we prove that for a general $p\in J$ the following matrix is non-singular: 
\begingroup
\setlength{\arraycolsep}{4pt}
\renewcommand{\arraystretch}{1.35}
\[
\begin{pmatrix}
\vartheta_2(n_1 p) & \vartheta_2(n_2 p) & \vartheta_2(n_3 p) & \vartheta_2(n_4 p) & \vartheta_2(n_5 p) \\
\vartheta_3(n_1 p) & \vartheta_3(n_2 p) & \vartheta_3(n_3 p) & \vartheta_3(n_4 p) & \vartheta_3(n_5 p) \\
\vartheta_4(n_1 p) & \vartheta_4(n_2 p) & \vartheta_4(n_3 p) & \vartheta_4(n_4 p) & \vartheta_4(n_5 p) \\
n_1\vartheta_1(n_1 p) & n_2\vartheta_1(n_2 p) & n_3\vartheta_1(n_3 p) & n_4\vartheta_1(n_4 p) & n_5\vartheta_1(n_5 p) \\
\vartheta_1'(n_1 p) & \vartheta_1'(n_2 p) & \vartheta_1'(n_3 p) & \vartheta_1'(n_4 p) & \vartheta_1'(n_5 p)
\end{pmatrix}
\]
\endgroup
This matrix is however of a  generalized Vandermonde type. Introducing the following algebraically independent functions $f_1=\vartheta_2$, $f_2=\vartheta_3$, $f_3=\vartheta_4$, $f_4=z\vartheta_4$ and $f_5=\vartheta_1'$, the statement above boils down to showing that 
$$\mbox{det}\bigl(f_j(n_i p)\bigr)_{i, j=1}^5\neq 0, \ \mbox{ for a general } p\in J.$$
This follows by considering the Taylor expansion of $f_1, \ldots, f_5$ at origin from \cite[Lemma 4]{FSZ}, which finishes the proof.  

\end{proof}

We shall also need to evaluate orders of elements in the kernel of Gaussian maps corresponding to direct sums of line bundles. We recall following \cite{Pa} that if $L$ and $M$ are line bundles on a smooth curve $C$, then we denote by 
$$\mu_{L,M}\colon H^0(C,L)\otimes H^0(C,M)\longrightarrow H^0(C, L\otimes M)$$
the usual multiplication map and by 
$$\gamma_{L, M}\colon \mathrm{Ker}(\mu_{L,M})\longrightarrow H^0(C, \omega_C\otimes L\otimes M)$$
the corresponding Gaussian map. If $L=M$, then we set $\mu_L:=\mu_{L,L\ \bigl|\mathrm{Sym}^2 H^0(L)}$ and  $\gamma_L:=\gamma_{L,L \bigl |\mathrm{Ker}(\mu_L)}$. The proof of the following result is standard and we skip the proof.

\begin{proposition}\label{prop:split1}
We fix a general $2$-pointed elliptic curve $[J,p,q]\in \cM_{1,2}$ and line bundles $L\in \mathrm{Pic}^a(J)$ and $M\in \mathrm{Pic}^b(J)$.
For every element $0\neq \rho\in \mathrm{Ker}(\gamma_{L,M})$, one has the inequality
$$\mathrm{ord}_p(\rho)+\mathrm{ord}_q(\rho)\leq a+b-2.$$
\end{proposition}

Similarly, one has the following elementary result on $\PP^1$:
\begin{proposition}\label{prop:gen0}
For every element $0\neq \rho \in \mathrm{Ker}(\mu_{\OO_{\PP^1}(a)})$, we have $\mathrm{ord}_p(\rho)\leq 2a-2$.
\end{proposition}

\vskip 4pt

\subsection{Degeneration of vector bundles and Gaussians} We shall now complete the proof of Theorem \ref{thm:gaussian2}. By contradiction, we assume that for a general curve $[C]\in \cM_{18}$, there exists a semistable vector $F$ of rank $2$ and $\mbox{deg}(F)=36$, with $h^0(C,F)\geq 10$  such that the kernel $\mbox{Ker}(\gamma_F)$ of the Gaussian map 
$$\gamma \colon  \mbox{Ker}(\mu_F)\longrightarrow H^0(C, \omega_C\otimes \mathrm{det}(F))$$ contains an element of rank at most $10$. Note that if $h^0(C,F)=10$, trivially, every element in $\mbox{Sym}^2 H^0(C,F)$ has rank at most $10$.

\vskip 3pt

We let $C$ degenerate to a chain of $18$ elliptic curves 
$$Y_0=J_1\cup \cdots \cup J_{18},$$
where $[J_i, p_i, q_i]\in \cM_{1,2}$ is a general $2$-pointed elliptic curve and $J_i$ meets $J_{i+1}$ at the point $q_i\sim p_{i+1}$, for $i=1, \ldots, 17$. We consider a smooth model $\mathcal{Y} \rightarrow \mbox{Spec}(R')$, where $R'$ is a discrete valuation ring,  whose geometric generic fibre is isomorphic to $C$  and the special fibre is $Y_0$. By performing a finite base change $S \rightarrow \mbox{Spec}(R')$, then resolving the $A_n$-singularities of $Y\times_{\mathrm{Spec}(R')} S$, we obtain a family of curves $\mathcal{X}\rightarrow S$ over a smooth one dimensional affine base, whose geometric generic fibre $X_{\overline{\eta}}$ is isomorphic to $C$ and its central fibre is a curve 
\begin{equation}\label{eq:X_0}
X_0=C_1\cup \ldots \cup C_m,
\end{equation}  
where $18$ of the components of $X_0$ are the elliptic curves $J_1, \ldots, J_{18}$, whereas the remaining components are smooth rational curves. We may assume that each $C_i$ has $2$ marked points $p_i$ and  $q_i$, such that $C_i$ and $C_{i+1}$ meet in a way that identifies the points $q_i$ and $p_{i+1}$. We may also assume that the last component $C_m$ is a smooth rational curve. Thus the curve $X_0$ is obtained from the stable curve $Y_0$ by inserting chains of rational singularities at (some of) its nodes.

\vskip 4pt

We now a \emph{polarization}, that is, a set  $\overline{w}:=(w_1, \ldots, w_m)$ of positive rational numbers such that $w_1+\cdots+w_m=1$. We also assume that $w_m>\frac{1}{2}$ and we choose $\overline{w}$ sufficiently general.

\begin{definition}\label{def:w-stable}
A rank $2$ vector bundle $E$ on $X_0$ is $\overline{w}$-stable if for every coherent subsheaf $G\subseteq E$, one has the following inequality
\begin{equation}\label{eq:stable_ineq}
\frac{\chi(G)}{\sum_{i=1}^m w_i \ \mathrm{rk}(G_{|C_i})}\leq \frac{\chi(E)}{2}.
\end{equation}
\end{definition}
Seshadri \cite[Theorem 2.1]{Se} constructed a moduli space $U_{X_0}^{\overline{w}}(2,36)$ of $\overline{w}$-semistable rank $2$ vector bundles on $X_0$ of total degree $36$. Moving to a relative setting, using for instance \cite[Theorem 0.2]{La} we choose a relatively ample polarization $\H$ on $\X$ such that 
$\frac{\H\cdot C_i}{\H\cdot X_0}=w_i$, for $i=1, \ldots, m$
and consider the relative moduli space 
$$\pi\colon \mathcal{U}_{\X/S}\bigl(2,36,\mathcal{H}\bigr)\longrightarrow S$$
of $\H$-semistable torsion-free sheaves of uniform rank $2$ and degree $36$ on the fibres of $\X\rightarrow S$. 
Thus, the fibre $\pi^{-1}(s)$ consists of those torsion-free sheaves of rank $2$ on the fibre $X_s=C_{s,1}\cup \ldots \cup C_{s,m_s}$, such that for each subsheaf $G\subseteq F$, one has the inequality 
$$\frac{\chi(G)}{\sum_{i=1}^{m_s} \frac{\H\cdot C_{s,i}}{\H\cdot X_s}}\leq \frac{\chi(F)}{2}.$$
Since we choose $\overline{w}$ generically, we have an identification $\pi^{-1}(0)\cong U_{X_0}^{\overline{w}}(2,36)$.

\vskip 3pt

Restricting to $X_0$, we may therefore assume there exists a rank $2$ vector bundle $\E$ on $\X$ such that $\E_{|X_{\eta}}\cong F$ and the restriction $\E_{|X_0}$ is a $w$-semistable vector bundle. In particular, for every subsheaf $G\subseteq \E_{|X_0}$, we have $\chi(G)\leq \sum_{i=1}^m w_i \ \mathrm{rk}(G_{|C_i})$. Equivalently, for every quotient $\E_{|X_0}\twoheadrightarrow Q$, we have 
\begin{equation}\label{eq:quotient_ineq}
\chi(Q)\geq \sum_{i=1}^m w_i \ \mathrm{rk}(Q_{|C_i}).
\end{equation}
We set $Y_i:=C_1\cup \ldots \cup C_i$, for $i=1, \ldots, m$.  By writing inequality (\ref{eq:quotient_ineq}) for the quotient $\E_{|X_0}\twoheadrightarrow \E_{|Y_i}$, respectively for the subsheaf $\E_{|Y_i}(-q_i)\hookrightarrow \E_{|X_0}$, we obtain that 
$$2w_{Y_i}\leq \chi(\E_{|Y_i})\leq 2w_{Y_i}+2,$$ which implies that $\chi(\E_{|Y_i})\in \{1,2\}$, or equivalently, $\mbox{deg}\bigl(\E_{|Y_i}\bigr)\in \{2g(Y_i)-1, 2g(Y_i)\bigr\}$. 

\vskip 3pt

We introduce the invariants $e_i:=\mbox{deg}(\E_{|Y_i})-2g(Y_i)$ and set $\epsilon_i:=e_i-e_{i-1}$, for $i=1, \ldots, m$. Then 
$\epsilon_i\in \{-1,0,1\}$ and  $\epsilon_1+\cdots+\epsilon_m=0$. 
Finally, we compute that $\mbox{deg}\bigl(\E_{|C_i}\bigr)=2g(C_i)+\epsilon_i$.

\subsection{Limit linear series.} Using the strategy pioneered by Eisenbud-Harris \cite{EH1} in rank one and by Teixidor \cite{T1}, \cite{Te} and \cite{T3} in higher rank, we now consider for each component $C_i$ of $X_0$ suitable twists of the vector $\E_{|X_0}$, which has the effect of concentrating all the sections on the given component $C_i$. Precisely, for each $i$, there is a unique twist $\E_i$ of $\E$ by a divisor $\OO_{\X}(\sum_{j=1}^m c_jC_j)$ supported on the central fibre of $\X\rightarrow S$ such that $\mbox{deg}\bigl(\E_{i|C_j}\bigr)=\epsilon_j$ for $j\neq i$. This follows because $X_0$ is a curve of compact type. Set 
\begin{equation}\label{eq:F_i}
F_i:=\E_{i|C_i}.
\end{equation}

Thus $F_i$ is a vector bundle on $C_i$ with $\mbox{deg}(F_i)=36+\epsilon_i$. We have an injection 
$$H^0(X_0, \E_{i|X_0})\hookrightarrow H^0(C_i, F_i).$$

For each $i$ there is a multiplication map $\mu_{F_i} \colon \mathrm{Sym}^2 H^0(C_i, F_i)\rightarrow H^0(C_i,\mathrm{Sym}^2 F_i)$ and a corresponding Gaussian $\gamma_{F_i}\colon \mbox{Ker}(\mu_{F_i})\rightarrow H^0(C_i, \omega_{C_i}\otimes \mathrm{det}(F_i))$. By semicontinuity and by the closeness of the rank condition, for each $i=1, \ldots, m$ we have elements 
\begin{equation}\label{eq:rhoi}
0\neq \rho_i\in \mathrm{Ker}(\gamma_{F_i}), \ \ \mbox{ such that } \ \mathrm{rk}(\rho_i)\leq 10.
\end{equation} 

It turns out that the vector bundles $F_i$ are very close to being stable. We have the following:

\begin{proposition}\label{prop:classif3}
Let $F_i$ be the vector bundle  defined by (\ref{eq:F_i}), with $\mathrm{deg}(F_i)=36+\epsilon_i$. Then:
\begin{enumerate}
\item If $\epsilon_i=0$, then $F_i$ is semistable.
\item If $\epsilon_i=-1$, then $C_i$ is elliptic and $F_i$ is stable.
\item If $\epsilon_i=1$, then if $C_i$ is an elliptic curve, then either $F_i$ is stable, or $F_i\cong A_i\oplus B_i$, where $A_i\in \mathrm{Pic}^{19}(C_i)$ and $B_i\in\mathrm{Pic}^{18}(C_i)$. If $C_i$ is rational, then $F_i\cong \OO_{C_i}(18)\oplus \OO_{C_i}(19)$.
\end{enumerate}
\end{proposition}
\begin{proof}
We consider a connected proper subbcurve $Y\subset X_0$ and set $s:=|Y\cap \overline{(X_0\setminus Y)}|$. Thus $s\in \{1,2\}$, depending on whether $Y$ contains an end curve of the chain of components of $X_0$ or not. We denote $\{x_1, \ldots, x_s\}:=Y\cap \overline{(X_0\setminus Y)}$. Assume $L$ is a saturated line subbundle of $\E_{|Y}$ and we write down the following exact sequence on $Y$:
$$0\longrightarrow L\longrightarrow \E_{|Y}\longrightarrow N\longrightarrow 0.$$ 
This induces an inclusion $L(-x_1-\cdots-x_s)\hookrightarrow \E_{|X_0}$. By stability, we find $\chi(L)-s\leq w_Y$, therefore $\mbox{deg}(L)\leq g(Y)+s-1$. By considering the surjection $\E_{|X_0}\twoheadrightarrow N$ and applying again stability, we obtain $\chi(N)\geq w_Y>0$, hence $\mbox{deg}(L)\leq \mbox{deg}(\E_{|Y})-g(Y)$. By adding together the two inequalities we obtained, we find $2\ \mbox{deg}(L)-\mbox{deg}(\E_{|Y})\leq s-1$.  The conclusion follows from this by setting $Y=C_i$ and using the classification of rank $2$ vector bundles on elliptic and rational curves. 
\end{proof}

Using the classification in Proposition \ref{prop:classif3}, we have the following result which will turn out to be important proof of Theorem \ref{thm:gaussian2}:

\begin{proposition}\label{prop:lemma4.2}
Let $F_i$ be as in Proposition \ref{prop:classif3} and $\rho_i\in \mathrm{Sym}^2 H^0(C_i,F_i)$ like in (\ref{eq:rhoi}). We denote by $G_i\subseteq F_i$ the smallest saturated subbundle such that $\rho_i\in \mathrm{Sym}^2 H^0(C_i,G_i)$. Then
$$\mathrm{ord}_{p_i}(\rho_i)+\mathrm{ord}_{q_i}(\rho_i)\leq 2\mu(G_i)-2g(C_i).$$
Moreover, if equality holds and $\mathrm{in}_{p_i}(\rho)$ lies on a line in $F_{|p_i}$, then $\mathrm{rk}(G_i)=1$.
\end{proposition}
\begin{proof}
There are two possibilities. Either $\mbox{rk}(G_i)=1$, in which case the conclusion follows from Proposition \ref{prop:split1}, or else, when $G_i=F_i$. If $F_i$ is stable and $\mbox{deg}(F_i)$ is odd, therefore $\mbox{deg}(F_i)\in \{35, 37\}$, then the conclusion follows from Proposition \ref{prop:elliptic1}. Suppose now $F_i$ is not stable, in which case from Propostion \ref{prop:classif3} we have an extension 
$$0\longrightarrow L\longrightarrow F_i\longrightarrow M\longrightarrow 0,$$
where $\mbox{deg}(M)=18$ and $\mbox{deg}(L)\in \{18,19\}$. Applying  Proposition \ref{prop:split1}, we can write 
$$\mathrm{ord}_{p_i}(\rho_i)+\mathrm{ord}_{q_i}(\rho_i)\leq \mathrm{deg}(L)+\mathrm{deg}(M)-2g(C_i)=2\mbox{deg}(F_i)-2g(C_i).$$

For the second part we have to prove that if $G_i=F_i$ and $\mathrm{in}_{p_i}(\rho_i)$ is supported on a line $\ell\subseteq F_{|p_i}$, then necessarily 
$\mathrm{ord}_{p_i}(\rho_i)+\mbox{ord}_{q_i}(\rho_i)\leq \mathrm{deg}(F_i)-2g(C_i)-1$. This is settled by a simple case by case analysis. The only case that requires some care is when $F_i$ is semistable and $\mbox{deg}(F_i)=36$. By performing the positive elementary transformation 
$$0\longrightarrow F_i \stackrel{\iota}\longrightarrow F_i'\longrightarrow \mathbb C_{p_i}\longrightarrow 0$$
induced by $\ell$, that is, with $\mbox{Ker}(\iota_{|p})=\ell$, it is easy to see that $F_i'$ is a stable rank $2$ vector bundle with $\mbox{deg}(F_i')=37$.
We now let  $\rho_i'\in \mbox{Sym}^2 H^0(C_i, F_i')$ be the image of $\rho_i$ under the map $\mbox{sym}^2 H^0(C,F_i)\hookrightarrow \mbox{Sym}^2 H^0(C_i, F_i')$. Note that $\mbox{ord}_{p_i}(\rho_i')=\mbox{ord}_{p_i}(\rho_i)+1$ and $\mbox{ord}_{q_i}(\rho_i')=\mbox{ord}_{q_i}(\rho_i)$. The conclusion follows from the last part of Proposition \ref{prop:elliptic1}.
\end{proof}

After all this preparation, we are prepared to prove Theorem \ref{thm:gaussian2}.

\vskip 5pt

\noindent \emph{Proof of Theorem \ref{thm:gaussian2}.} We retain  the notation introduced before. Recalling that we have chose the elements $0\neq \rho_i\in \mbox{Sym}^2 H^0(C_i, F_i)$ and that the curves $C_i$ and $C_{i+1}$ meet at the point $q_i\sim p_{i+1}$, we first record the usual compatibility condition for sections of a limit linear series 
\begin{equation}\label{eq:compatible1}
\mathrm{ord}_{q_i}(\rho_i)+\mathrm{ord}_{p_{i+1}}(\rho_{i+1})\geq 36.
\end{equation}
We now claim that the following inequality also holds
\begin{equation}\label{eq:compatible2}
\mathrm{ord}_{p_i}(\rho_i)+\mathrm{ord}_{q_i}(\rho_i)\leq 36+\epsilon_i-2g(C_i).
\end{equation}

\section{Stacks of bundles with canonical determinant on pseudostable curves}

For the calculation of the class $[\dd2_g]$ we find it more convenient to replace the moduli space $\mm_g$ of stable curves with the moduli space $\mm_g^{\mathrm{ps}}$ of pseudo-stable curves, see \cite{HH}. In this moduli space curves with elliptic tails are replaced by cuspidal curves and there is a divisorial contraction 
$\phi\colon \mm_g\rightarrow \mm_g^{\mathrm{ps}}$ contracting the boundary divisor $\Delta_1$ of $\mm_g$. 

Let $\cM^{\circ}_g$ denote the open substack of $\mm_g^{\mathrm{ps}}$ consisting of smooth curves or singular curves that have either one node or one cusp. We then consider the moduli stack $$\sigma\colon \cU_{g}^{2g-2}\longrightarrow \cM_g^{\circ}$$ parametrizing semistable torsion-free sheaves of rank $2$ on curves $[C]\in \cM_g^{\circ}$. We now fix $g$ and $k$ such that $3g-2={k+1\choose 2}$ and we denote by $\cU\subseteq \cM_g^{\circ}$ the open set obtained by removing those curves $[C]\in \cM_g^{\circ}$ which possess either a \emph{strictly semistable} locally free sheaf $E$ with $\mbox{det}(E)\cong \omega_C$ and $h^0(C,E)\geq k$, or a non-locally free sheaf $E$ of degree $2g-2$ such that $\mbox{Hom}_C\bigl(\bigwedge^2 E, \omega_C)\neq 0$ and $h^0(C,E)\geq k$.

For a smooth curve $C$ of genus $g-1$ and a divisor $D=x+y\in C_2$ we denote by $C_{x+y}$ the pseudo-stable curve of genus $g$ obtained by pinching the points $x$ and $y$. If $x\neq y$, then $C_{xy}$ is a nodal curve. whereas $C_{2x}$ is a one-cuspidal curve. We denote by 
$$\nu\colon C\longrightarrow C_{x+y}$$
the normalization map. Note that $\nu^*(\omega_{C_{x+y}})\cong \omega_C(x+y)$. 

\begin{proposition}\label{prop:U}
One has $\mathrm{codim}(\cM_g^{\circ}\setminus \cU, \cM_g^{\circ})\geq 2$. Moreover, for a general $[C]\in \cM_{g-1}$, one has
$\bigl\{C_{x+y}:x+y\in C_2\bigr\}\subseteq \cU$. 
\end{proposition}
\begin{proof}
Assume first $C$ is a smooth curve of genus $g$ having a strictly semistable vector bundle $E\in SU_C(2,\omega_C,k)$. Then we have an extension 
$$0\longrightarrow A\longrightarrow E\longrightarrow \omega_C\otimes A^{\vee}\longrightarrow 0,$$
such that $\mbox{deg}(A)=g-1$. Since $k\leq h^0(C,E)\leq h^0(C,A)+h^0(C, \omega_C\otimes A^{\vee})=2h^0(C,A)$, we obtain $h^0(C,A)\geq \frac{k}{2}$. Since the Brill-Noether number $\rho(g, \lceil\frac{k}{2}\rceil-1,g-1)\leq -2$, it follows that from \cite{EH3} that the locus of such curves in $\cM_g$ has codimension at least $2$.

\vskip 4pt

Assume now $X=C_{x+y}$ is a singular curve, where $[C]\in \cM_{g-1}$ is general. Assume there exists a torsion-free sheaf $E$ of rank $2$  on $X$ with $h^0(X,E)\geq k$ and a non-zero map $\varphi\colon \bigwedge^2 E\rightarrow \omega_X$. Suppose $E$ is not locally free at $u=\nu(x)=\nu(y)$. Set 
$$F:=\nu^*E/\mathrm{tors}(\nu^*E).$$ Then we have an exact sequence on $X$
$$0\longrightarrow E\longrightarrow \nu_*F\longrightarrow Q\longrightarrow 0,$$
where $Q$ is a finite length sheaf supported at $u$. Since $E$ is not free at $p$, necessarily $\mbox{Im}(\phi)\subseteq \mathfrak{m}_u\cdot \omega_X$, where 
$\mathfrak{m}_u\subseteq \OO_{X,u}$ is the maximal ideal. We obtain from this that $\mbox{length}(Q)=0$, therefore $\mbox{det}(F)\cong \omega_C$ and $h^0(C,F)=h^0(X,E)\geq k$. This contradicts \cite{Te}. For dimension reasons the Mukai-Petri map 
$\mu_F\colon \mbox{Sym}^2 H^0(C,F)\rightarrow H^0(C, \mbox{Sym}^2 F)$ cannot be injective. 
\end{proof} 

We then introduce the proper non-abelian Brill-Noether stack
\begin{equation}\label{eq:stack1}
\sigma\colon \cB_{g,k}\longrightarrow \cU
\end{equation}
parametrizing locally free sheaves $E$ on $[C]\in \cU$ satisfying $\bigwedge^2 E\cong \omega_C$ and $h^0(C,E)=k$. The properness of $\sigma$  follows from Proposition \ref{prop:U}.
 
\subsection{A test surface in $\mm_g^{\mathrm{ps}}$.} The divisor class calculations involving Koszul divisors in \cite{F2}, \cite{F3}, \cite{FJP} have been carried out by computing the intersections of the divisors in questions against standard test curves in the boundary of $\mm_g$. Here we take an alternative route and, instead, we compute directly the intersection of $\dd2_g$ against a test surface in $\mm_g^{\mathrm{ps}}$. This will determine both the $\lambda$ and the $\delta_0$-coefficient of $[\dd2_g]$.

\vskip 4pt

We fix a general curve $C$ of genus $g-1$ and consider the following morphism 
\begin{equation}\label{eq:test_surface}
j\colon C\times C\longrightarrow \mm_g^{\mathrm{ps}}, \ \  j(x,y):=[C_{x+y}].
\end{equation}
Thus j maps the diagonal $\Delta$ to the cuspidal locus in $\mm_g^{\mathrm{ps}}$. We denote $\lambda^{\mathrm{ps}}, \delta_{\mathrm{irr}}^{\mathrm{ps}}, \delta_2^{\mathrm{ps}}, \ldots, \delta_{\lfloor \frac{g}{2}\rfloor}$ the generators of $CH^1(\mm_g^{\mathrm{ps}})$. Then, recalling that $\phi\colon \mm_g\rightarrow \mm_g^{\mathrm{ps}}$ denotes the divisorial contraction of $\Delta_1$, the following relations are easy to prove:

\begin{proposition}\label{prop:pullback}
One has $\phi^*\bigl(\lambda^{\mathrm{ps}}\bigr)=\lambda+\delta_1$, $\phi^*(\delta_i^{\mathrm{ps}})=\delta_i$ for $i=2, \ldots, \lfloor \frac{g}{2}\rfloor$ and 
$$\phi^*\bigl(\delta_{\mathrm{irr}}^{\mathrm{ps}}\bigr)=\delta_0+12\delta_1.$$
\end{proposition}
\begin{proof}
The parts that require an explanation are the one concerning $\phi^*\bigl(\delta_{\mathrm{irr}}^{\mathrm{ps}}\bigr)$ and $\phi^*\bigl(\lambda^{\mathrm{ps}}\bigr)$. Clearly, one has relations 
$\phi^*\bigl(\delta_{\mathrm{irr}}^{\mathrm{ps}}\bigr)=\delta_0 + a\ \delta_1\ \mbox{ and } \ \phi^*\bigl(\lambda^{\mathrm{ps}}\bigr)=\lambda+c\ \delta_1$, for certain constants $a, c\in \mathbb Q$. We consider the test curve $R\subseteq \Delta_1$ obtained by attached to a general pointed curve $[C,q]\in \cM_{g-1,1}$ a pencil of cubic curves $\{[J_t,p_t]\}_{t\in \PP^1}$ at one of the base points of the pencil. Then, it is well-known \cite{HM} that $R\cdot \lambda=1$, $R\cdot \delta_0=12$ and $R\cdot \delta_1=-1$. On the other hand $\phi$ contract the curve $R\subseteq \mm_g$ to a point, therefore 
$$0=R\cdot \phi^*\bigl(\delta_{\mathrm{irr}}^{\mathrm{ps}}\bigr)=R\cdot \delta_0+a(R\cdot \delta_1)=12-a,$$
which yields $a=12$. Similarly, $0=R \phi^*\bigl(\lambda^{\mathrm{ps}}\bigr)=R\cdot \lambda+c(R\cdot \delta_1)=1-c$, thus $c=1$, which finishes the proof.
\end{proof}
   
\begin{corollary}   
Let $\cD$ be an effective divisor on $\cM_g$ and we denote by $\overline{\cD}$ and by $\overline{\cD}^{\mathrm{ps}}$ the closure of $\cD$ in $\mm_g$ and $\mm_g^{\mathrm{ps}}$ respectively. Then:
\begin{enumerate}
\item The $\lambda$-coefficients of $\overline{\cD}$ and $\overline{\cD}^{\mathrm{ps}}$ coincide.
\item The $\delta_0$-coefficient of $\overline{\cD}$ coincides with the $\delta_{\mathrm{irr}}$-coefficient of $\overline{\cD}^{\mathrm{ps}}$.
\end{enumerate}
\end{corollary}    
  
With this preparation, we describe the restriction of the generators of $CH^1(\mm_g^{\mathrm{ps}})$ to the test surface $C\times C$. We introduce the two projections:
\[
C \xleftarrow{\pi_1} C \times C \xrightarrow{\pi_2} C
\]
One has the following:

\begin{proposition}\label{prop:pullback_surface}
One has $j^*(\lambda^{\mathrm{ps}})=[\Delta]$ and $j^*\bigl(\delta_{\mathrm{irr}}^{\mathrm{ps}}\bigr)=\pi_1^*(\omega_C^{\vee})\otimes \pi_2^*(\omega_C^{\vee})\otimes \OO_{C\times C}(10\Delta)$.
\end{proposition}

Given a general  curve $[C,x]\in \cM_{g-1,1}$ we consider the following injections 
\begin{equation}\label{eq:jx}
j_x\colon C\hookrightarrow \cU, \ \  y\mapsto [C_{x+y}] \ \ \ \mbox{ and } \ \ \ j_{\Delta}\colon C\hookrightarrow \cU, \ \ y\mapsto [C_{2y}].
\end{equation}

As a consequence of Proposition \ref{prop:pullback_surface}, we also record the following formulas:
\begin{equation}\label{eq:pullbacks}
j_x^*\bigl(\lambda^{\mathrm{ps}}\bigr)=1, \ \ j_x^*\bigl(\delta_{\mathrm{irr}}^{\mathrm{ps}}\bigr)=2g-14, \ \ j_{\Delta}^*\bigl(\lambda^{\mathrm{ps}}\bigr)=4-2g, \ \ j_{\Delta}^*\bigl(\delta_{\mathrm{irr}}^{\mathrm{ps}}\bigr)=-24(g-2).
\end{equation}

Recalling that our goal is to compute the (virtual) class  $[\dd2_g]^{\mathrm{vir}}$ whenever $g$ and $k$ satisfy $\beta(2,g,k)=-1$, by writing 
$$\bigl[\dd2_g\bigr]^{\mathrm{vir}}:=\bigl(\sigma_*[\mathcal{B}_{g,k}]\bigl)^{\mathrm{vir}}=a\lambda-b_0\delta_0-\cdots-b_{\lfloor \frac{g}{2}\rfloor} 
\delta_{\lfloor \frac{g}{2}\rfloor},$$
by using the relations (\ref{eq:pullbacks}) we can deteremine the coefficients $a$ and $\delta_0$ as follows:
\begin{equation}\label{eq:a_and_b}
j_x^*\bigl(\sigma_*[\cB_{g,k}]\bigr)=a+(2g-14)b_0 \ \ \mbox{ and } \ \ j_{\Delta}^*\bigl(\sigma_*[\cB_{g,k}]\bigr)=(2g-4)(12b_0-a).
\end{equation}

Therefore, to prove Theorem \ref{thm:main} when $k=10$ and $g=19$, it will suffice to determine explicitly the intersection numbers 
$j_x^*\bigl(\sigma_*[\cB_{19,10}]\bigr)$ and $j_{\Delta}^*\bigl(\sigma_*[\cB_{19,10}]\bigr)$.

\subsection{The curve $\T_C$ as a Lagrangian degeneracy locus.} Recall that for a curve $C$ of genus $g-1$ we have introduced the $(3g-4)$-dimensional variety $\cN_C$ parametrizing pairs $(x+y,V)$, where $x+y\in C_2$ and $V\in SU_C(2,\omega_C(-x-y))$ and the subvariety $\T_C\subseteq \cN_C$ via (\ref{eq:bn_pairs}). Recall also that for each $(x+y,V)$ as above, we have set $F:=V(x+y)$, thus $\mathrm{det}(F)\cong \omega_C(x+y)$. We denote the two projections 
\[
C \stackrel{\mathrm{pr}_C}\longleftarrow C \times \cN_C \stackrel{\mathrm{pr}_2}\longrightarrow \cN_C.
\]
By working whenever necessary on the corresponding stack, we consider the universal rank $2$ vector bundles $\cV$ and $\F$ on the universal curve $C\times \cN_C$ . Therefore, for each point $[x+y,V]\in \cN_C$ we have 
$$\cV_{|\mathrm{pr}_2^{-1}([x+y,V])}\cong V \ \mbox{ and } \ \F_{|\mathrm{pr}_2^{-1}([x+y,V])}\cong F.$$

We fix an effective divisor $A=p_1+\cdots+p_a\in C_a$, of large degree $a\gg 0$.

\vskip 3pt

We introduce the following vector bundles on $\cN_C$:
\begin{equation}\label{eq:bundles}
\H:=\bigl(\mathrm{pr}_2\bigr)_*\Bigl(\F\otimes \mathrm{pr}_C^*\OO_C(A)/\cV\otimes \mathrm{pr}_C^*\OO_C(-A)\Bigr) \ \ \mbox{ and }
\cW:=  \bigl(\mathrm{pr}_2\bigr)_*\Bigl(\cV/\cV\otimes \mathrm{pr}_C^*\OO_C(-A))\Bigr). 
\end{equation}
Note that $\mbox{rk}(\H)=4a+4$ and $\mbox{rk}(\cW)=2a$. For each point $[x+y,V]$, we have the following canonical identification of the fibres
$$\H_{|[x+y,V]}\cong V(A+x+y)_{|2A+x+y}\  \ \  \mbox{ and } \ \ \cW_{|[x+y,V]}\cong V_{|A}.$$
Finally, let us introduce the rank $2a+2$ vector bundle on $\cN_C$
$$\cW':=\bigl(\mathrm{pr}_2\bigr)_*\Bigl(\F\otimes \mathrm{pr}_C^*\OO_C(A)\Bigr).$$
Note that $\H$ is endowed with a non-degenerate skew-symmetric pairing
$$q\colon \H\otimes \H\longrightarrow \OO_{\cN_C}, \ \ \ \ s\wedge t\mapsto \sum_{p\in \mathrm{supp}(2A+x+y)} \mathrm{Res}_p(s\wedge t).$$
With respect to this pairing $\cW'$ is a Lagrangian subbundle, while $\cW$ is also an isotropic bundle. Note that 
$$\cW_{|[x+y,V]}\cap \cW'_{|[x+y,V]}=H^0(C,V), \ \mbox{ for every } [x+y,V]\in \cN_C.$$
With this description,  we have the following identification of $\T_C$ as a degeneracy locus 
\begin{equation}\label{eq:pragacz}
\T_C=\Bigl\{[D,V]\in \cN_C:\mathrm{dim}\bigl(\cW_{|[D,V]}\cap \cW'_{|[D,V]}\bigr)\geq k-2\Bigr\}.
\end{equation}

This realization of $\T_C$ as a Lagrangian degeneracy locus via (\ref{eq:pragacz}) opens the way to computing the class of $\T_C$ as a Pfaffian determinant in terms of characteristic classes on $\cN_C$ in the spirit of \cite{AF}. We recall the following:
\begin{definition}\label{def:pfaffian}
For a set $(c_p)_{p\in \mathbb Z_{>0}}$ of formal variables, where $\mbox{deg}(c_p)=p$,  we set 
$$\mathrm{Pf}_{p,q}(c):=c_pc_q+2\sum_{i=1}^p (-1)^i c_{p+i}c_{q-i}.$$ Then for a partition 
$\lambda=(\lambda_1>\cdots > \lambda_{k-2})$, we define
$$\mathrm{Pf}_{\lambda}(c):=\mathrm{Pf}\bigl(\mathrm{Pf}_{\lambda_i \lambda_j}(c)\bigr)_{i, j=1, \ldots,k-2}.$$
\end{definition}
Note that $\mathrm{Pf}_{\lambda}(c)$ has total degree $|\lambda|=\lambda_1+\cdots+\lambda_{k-2}$ in the variables $c_p$.  

\vskip 4pt

Going back to (\ref{eq:pragacz}), we obtain that the virtual class of $\T_C$ is given by the formula 
\begin{equation}\label{eq:virtual_class}
[\T_C]^{\mathrm{vir}}=\mathrm{Pf}_{(k,\ldots, 3)}\bigl(c(\H-\cW-\cW')\bigr))=\mathrm{Pf}_{(k, k-1, \ldots,3)}\bigl(c(-R\mathrm{pr}_{2,*}(\cV)\bigr)\in CH^{3g-5}(\cN_C).
\end{equation}

Since $\T_C$ is indeed a smooth curve, the formula (\ref{eq:virtual_class}) computes the actual (rather than the virtual) class of $\T_C$. To compute the class appearing (\ref{eq:virtual_class}) one faces the usual difficulty that the moduli space $SU_C(2,\omega_C(-x-y))$ is singular. To overcome this, one has to pass like in \cite{FJP1}, \cite{FV} to the \emph{Hecke correspondence} which has the effect of changing the parity of the degree of the determinant bundle in question.

\section{Two Hecke transformations}  We fix a general curve $[C,x]\in \cM_{g-1,1}$. In order to compute the class $\bigl[\dd2_g\bigr]$ it is necessary to determine the pullbacks of the class $\sigma_*[\cB_{g,k}]$ under the maps $j_x$ and $j_{\Delta}$ introduced in (\ref{eq:jx}). We begin by determining the class $j_x^*\bigl(\sigma_*[\cB_{g,k}]\bigr)$.

\vskip 3pt

The moduli space $SU_C(2,\omega_C(-x))$ is smooth of dimension $3g-6$. We denote by $\L_{\mathrm{odd}}$  the ample generator of $\mbox{Pic}\bigl(SU_C\bigl(2,\omega_C(-x))\bigr)$ and set 
$\alpha:=c_1\bigl(\L_{\mathrm{odd}}\bigr)$. We also introduce the two projections: 
\[
C \xleftarrow{p_1} C \times SU_C(2, \omega_C(-x)) \xrightarrow{p_2} C
\]

We choose  the universal rank $2$ vector bundle $\F^-$ on $C\times SU_C\bigl(2, \omega_C(-x)\bigr)$ normalized such that $\mbox{det}(\F^-)\cong p_1^* \bigl(\omega_C(-x))\otimes p_2^*(\L_{\mathrm{odd}})$. We define the \emph{Hecke correspondence}
\[
\rho\colon \PP(\F^-)\longrightarrow C\times SU_C(2, \omega_C(-x)).
\]
  
The Hecke correspondence is the parameter space of elementary transformations 
\begin{equation}\label{eq:hecke}
t=\bigl[0\longrightarrow V\longrightarrow F^-\longrightarrow  \mathbb \ell_{y}\longrightarrow 0\bigr],
\end{equation}
where $F^-\in SU_C(2,\omega_C(-x))$ and $\ell_y\in \PP\bigl((F_{|y}^-)^{\vee}\bigr)$. Note that $V$ is a rank $2$ vector bundle on $C$ with $\mbox{det}(V)\cong \omega_C(-x-y)$. One also has a morphism 
$$\chi \colon \PP(\F^-)\longrightarrow \cN_C,$$ 
which assigns to the elementary transformation (\ref{eq:hecke}) the pair $[x+y, V]$.

\vskip 4pt

Furthermore, denoting by $\pi\colon C\times \PP(\F^{-})\rightarrow \PP(\F^-)$ the second projection and by $\iota\colon \PP(\F^-)\hookrightarrow C\times \PP(\F^-)$ the diagonal embedding, we have the following diagram: 

\[
\begin{tikzcd}[column sep=large,row sep=large]
\PP(\F^-) \arrow[r,hook,"\iota"] \arrow[dr,"\mathrm{id}"']
  & C\times\PP(\F^-) \arrow[r,"\mathrm{id}_C\times\rho"] \arrow[d,"\pi"]
  & C\times C\times SU_C(2, \omega_C(-x)) \arrow[d,"\mathrm{pr}_{23}"] \\
  & \PP(\F^-) \arrow[r,"\rho"']
  & C\times SU_C(2, \omega_C(-x))
\end{tikzcd}
\]

Now we are in a position to compute the intersection number of the divisor $\dd2_{19}$ with the test curve induced by the map $j_x\colon C\hookrightarrow \mm_{19}^{\mathrm{ps}}$:

\vskip 4pt

\begin{proposition}\label{prop:intnum7}
One has $j_x^*\bigl(\sigma_*[\cB_{19,10}])=4013$.
\end{proposition}
\begin{proof}

 Following both \cite[Section 5]{Mu} and \cite[\S 6]{FJP1}, we are interested in the following $1$-dimensional Lagrangian degeneracy locus inside the smooth variety $\PP(\F^-)$:  
\[
B_{\PP(\F^-)}(k-2):=\Bigl\{\Bigl(y, \bigl[0\longrightarrow V\longrightarrow F^-\longrightarrow  \ell_{y}\rightarrow 0\bigr]\Bigr) \in \PP(\F^-): h^0(C, V)\geq k-2\Bigr\}.
\]
Note that $$B_{\PP(\F^-)}(k-2)=\chi^{-1}\Bigl(j_x^*(\sigma_*[\cB_{g,k}])\Bigr).$$

We introduce the rank $2$ vector bundle $\cV$ on $C\times \PP(\F^-)$ defined by the sequence
\begin{equation}\label{eq:defV}
0\longrightarrow \cV \longrightarrow (\mathrm{id}_C\times \rho)^*\bigl(\mathrm{pr}_{13}^*\F^-\bigr) \longrightarrow \iota_*\OO_{\PP(\F^-)}(1)\longrightarrow 0.
\end{equation}
Then, arguing exactly the same way as in (\ref{eq:virtual_class}), we obtain that
\begin{equation}\label{eq:intnumb1}
j_x^*\bigl(\sigma_*[\cB_{19,10}]\bigr)=\frac{1}{2}\int_{\PP(\F^-)} \alpha\cdot \mathrm{Pf}_{(10, 9, \ldots, 3)}\bigl(c(-R\pi_*\cV)\bigr)\in H^{106}\bigl(\PP(\F^-), \mathbb Q\bigr).
\end{equation}
The factor $\frac{1}{2}$ is justified by the fact that $\chi$ is a $\PP^1$-bundle over its image in $\cN_C$ and, as explained in \cite{FJP1},  one has to divide by the order of the anticanonical bundle of $\PP^1$.

\vskip 4pt

We consider the K\"unneth decomposition of the Chern classes of $\F^-$.  Using the chosen normalization of $\F^-$, we can write 
\begin{equation*}\label{eq:chern_univ}
c_1(\F^-)=\alpha+(2g-5)\eta \ \ \mbox{ and } \ \ c_2(\F^-)=\frac{\alpha^2-\beta}{4}+\psi+(g-2) \eta\otimes \alpha,
\end{equation*}
where $\eta:=[x] \in H^2(C,\mathbb Q)$ is the class of the marked point, $\beta \in  H^4\bigl(SU_C(2,\omega_C(-x)), \mathbb Q\bigr)$
and $\psi \in H^3\bigl(SU_C(2,\omega_C(-x)), \mathbb Q\bigr)\otimes H^1(C,\mathbb Q)$. We also consider the class
\[
\gamma \in H^6\bigl(SU_C(2,\omega_C(-x)),\mathbb Q\bigr)
\]
defined by the following  formula
$\psi^2=\eta\otimes \gamma$. 

\vskip 4pt

Setting $h:=c_1\bigl(\OO_{\PP(\F^-)}(1)\bigr)\in H^2(\PP(\F^-), \mathbb Q)$, we have the relation 
\begin{equation}\label{eq:quadratic}
h^2=\bigl(\alpha+(2g-5)\eta\bigr) h-\frac{\alpha^2-\beta}{4}-\psi-(g-2)\alpha \eta
\end{equation}
from which we determine recursively all the powers of $h$. The Chern classes appearing in (\ref{eq:intnumb1}) are determined from the defining sequence (\ref{eq:defV}) and we obtain the following relation in $K_0(\PP(\F^-))$:
\begin{equation}\label{eq:int6}
-R\pi_*\cV=\OO_{\PP(\F^-)}(1)-(p_2\circ \rho)^*\bigl((Rp_2)_*\F^-\bigr).
\end{equation}

\vskip 5pt

The Chern classes appearing in (\ref{eq:int6}) are determined by a routine application of the Grothendieck-Riemann-Roch theorem for the projection 
$$p_2\colon C\times SU_C(2, \omega_C(-x))\longrightarrow SU_C(2, \omega_C(-x)).$$ We can express the polynomial in (\ref{eq:intnumb1}) as a sum of monomials in $\alpha, \beta, \gamma$ and the class $h$. The powers of $h
$ can be successively reduced via a repeated application of (\ref{eq:quadratic}) and, at the end, we obtain a polynomial of degree $3g-6=51$ in $\alpha, \beta, \gamma$. All the top monomials in these classes are given by the following formula of Thaddeus \cite{Th}. Precisely, for $m+2n+3p=3g-6=51$, we have
\begin{equation}\label{eq:thaddeus}
\int_{SU_C(2, \omega(-x))} \alpha^m  \beta^n  \gamma^p=(-1)^{g-p-1}\frac{(g-1)! m!}{(g-p-1)! q!}2^{2g-4-p}(2^q-2)B_q,
\end{equation}
where $q=m+p-1$ and $B_q$ denotes the $q$-th Bernoulli number. Evaluating the terms, we obtain the desired conclusion, that is, 
$j_x^*\bigl(\sigma_*[\cB_{19,10}])=4013$. This finishes the proof. 
\end{proof}

\vskip 4pt

\subsection{The second Hecke transformation}
We now move on to the second intersection-theoretic formula needed in order to prove Theorem \ref{thm:m19}. We recall the definition of the map $j_{\Delta}\colon C\hookrightarrow \cU$  from (\ref{eq:jx}).

\begin{proposition}\label{prop:intnumb8}
We fix a general curve $[C]\in \cM_{18}$. Then $j_{\Delta}^*\bigl(\sigma_*[\cB_{19,10}]\bigr)=25126$.
\end{proposition}

The number counted in Proposition \ref{prop:intnumb8} is that of those stable rank $2$  vector bundles $V$ on $C$ with $h^0(C,V)\geq k-2=8$ and $\mbox{det}(V)\cong \omega_C(-2y)$, for a certain point $y\in C$. Of course $k=10$, when $g=19$. For such a vector bundle $V$, we set $G:=V(y)$, thus $\mbox{det}(G)\cong \omega_C$. Thus Proposition \ref{prop:intnumb8} becomes the count of those bundles $G$ with canonical determinant such that $h^0(V; G(-y))\geq k-2$, fora point $y\in C$.  However, if we follow this strategy, we encounter the usual problem of the moduli space $SU_C(2,\omega_C)$ being singular. As in \cite[\S6]{FJP1}, we employ another Hecke transformation and realize the vector bundle $G$ as the kernel of an elementary transformation of a bundle with determinant $\omega_C(x)$, and only then,we  apply the condition $h^0(C,G(-y))\geq k-2$. 

\vskip 4pt

We start again with a general curve $[C,x]\in \cM_{g-1,1}$, choose a universal rank $2$ vector bundle $\F^+$ on $C\times SU_C(2, \omega_C(x))$ and set 
$$\F^+_{x}:=\F^+_{|\{x\}\times SU_C(2,\omega_C(x))}.$$ 
Like in \cite[\S 6.1]{FJP1}, the projectivization $\PP(\F_x^+)\rightarrow SU_C(2,\omega_C(x))$ parametrizes elementary transformations based at the fixed point $x$, that is,
\begin{equation}\label{eq:hecke2}
t=\bigl[0\longrightarrow G\longrightarrow F^+\longrightarrow  \mathbb \ell_{x}\longrightarrow 0\bigr],
\end{equation}
where $F^+\in SU_C(2,\omega_C(x))$ and $\ell_x\in \PP\bigl((F_{|x}^-)^{\vee}\bigr)$. Note that $G$ is a rank $2$ vector bundle on $C$ with $\mbox{det}(G)\cong \omega_C$. Just in the previous case, we introduce a commutative diagram
\[
\begin{tikzcd}[column sep=large,row sep=large]
C\times \PP(\F^+_x) \arrow[r,hook,"\iota_x"] \arrow[dr,"\mathrm{id}"']
  & C\times C\times \PP(\F^+_x) \arrow[r,"\mathrm{id}_C\times\rho"] \arrow[d,"\pi"]
  & C\times C\times SU_C(2, \omega_C(x)) \arrow[d,"\mathrm{pr}_{23}"] \\
  & C\times \PP(\F^+_x) \arrow[r,"\rho"']
  & C\times SU_C(2, \omega_C(x))
\end{tikzcd}
\]
where $\iota_x(y,t):=(x,y,t)$. We introduce the universal elementary transformation 
$$0\longrightarrow \G\longrightarrow (\mathrm{id}_C\times \rho)^*\mathrm{pr}^*_{1,3}(\F)\longrightarrow (\iota_x)_*\OO_{\PP(\F_x^+)}(1)\longrightarrow 0.$$
Finally, we consider the diagonal divisor $\Gamma\subseteq C\times C\times \PP(\F_x^+)$ and set 
$$\cV:=\G(-\Gamma).$$

Thus, having fixed a point $(y, t)\in C\times \PP(\F_x^+)$, with $t$ being like in (\ref{eq:hecke2}), we have 
$$\cV_{|C\times \{(y,t)\}}\cong \mbox{Ker}\bigl\{F^+\longrightarrow \ell_x\bigr\}(-y).$$ 
Observe that $\mbox{det}\bigl(\cV_{|C\times\{(y,t)\}}\bigr)\cong \omega_C(-2y)$. The answer to Proposition 
\ref{prop:intnumb8} will be a Pfaffian polynomial in the Chern classes of $R\pi_*(\cV)$.

\vskip 5pt

\noindent \emph{Proof of Proposition \ref{prop:intnumb8}.} 
Keeping all the notation of proposition \ref{prop:intnum7}, we have the following expressions for the Chern classes of the universal bundle:
$$c_1(\F^+)=\alpha+(2g-3)\eta, \ \ \mbox{ and } \ c_2(\F^+)=\frac{\alpha^2-\beta}{4} +\psi+(g-1)\eta\otimes \alpha.$$

We have the following formula
$$j_{\Delta}^*\bigl(\sigma_*[\cB_{19,10}]\bigr)=\int_{C\times \PP(\F_x^+)}\frac{\rho^*\pi_2^*(\alpha)}{2}\mathrm{Pf}_{(10, \ldots, 3)}\Bigl(c(-R\pi_*\cV)\otimes \mathcal{L}_{\mathrm{odd}}^{-\frac{1}{2}}\Bigr).$$
Using again the formulas from \cite{Th} for the top intersection numbers in the classes $\alpha$, $\beta$ and $\gamma$, we obtain the desired formula. 

\hfill $\Box$

\section{The class of the non-abelian Brill-Noether divisor on $\mm_{19}$}
We now set $k=10$ and $g=19$ and we consider the morphism $\sigma\colon \cB_{19,10}\rightarrow \cU$ introduced in (\ref{eq:stack1}). We complete the proof of Theorem \ref{thm:m19} and show that the virtual class $\bigl[\dd2_{19}\bigr]^{\mathrm{vir}}$ equals the class of $\bigl[\dd2_{19}\bigr]$. We have the following result:

\begin{theorem}\label{thm:reality}
We fix a general curve $[C]\in \cM_{18}$. Then the stack $\sigma\colon \cB_{19,10}\rightarrow \cU$ is smooth and of the expected dimension $53=3g-4$ in a neighborhood of the test surface $$\sigma^*j(C\times C)\subseteq \cB_{19,10}.$$ Furthermore, no component of $\cB_{19,10}$ dominates the boundary of $\cU$ and every irreducible component mapping onto a divisor in $\cU$ is generically finite onto its image.
\end{theorem}  
\begin{proof}
Recall, once more, that $\T_C$ has been introduced in (\ref{eq:bn_pairs}). Theorem \ref{thm:trans1} established that when $C$ is general, then $\T_C$ is a smooth curve. Given every point $[x+y,V]\in \T_C$, where $V$ is a stable rank $2$ vector bundle satisfying $\mathrm{det}(V)\cong \omega_C(-x-y)$, denoting, as usual, by $\nu\colon C\rightarrow C_{x+y}$ the normalization map, we have an induced vector bundle $E$ on $C_{x+y}$ with $\nu^*(E)\cong V(x+y)$. Clearly, $\mathrm{det}(E)\cong \omega_{C_{x+y}}$ and $$h^0(C_{x+y},E)=h^0(C, V(x+y))=10.$$ 

\vskip 4pt

The stack $\cB_{19,10}$ has a determinantal structure from which it follows that since $\beta(2,19,10)=-1$, each of its irreducible components has dimension at least $3g-4=53$. For a general curve $C$ one has the following cartesian diagram, where $\widetilde{\T}_C:=\T_C\times_{C_2}(C\times C)$ is the natural double cover of $\T_C$ and the first vertical arrow denotes the natural projection $\pi_1\colon \widetilde{T}_C\rightarrow C\times C$: 
\[
\xymatrixcolsep{8pc}
\xymatrix{
\widetilde{\T}_C \ar[r]^{} \ar[d]^{\pi_1}& \cB_{19,10} \ar[d]^{\sigma}\\
C\times C \ar[r]^{j} & \cU}
\]
For a point $[x+y,V]\in \T_C$, keeping the notations introduced above,  we write the following exact sequence
$$0\longrightarrow T_{[x+y,V]}(\T_C)\longrightarrow T_{x+y}(C_2)\oplus T_{[C_{x+y},E]}(\cB_{19,10})\longrightarrow T_{[C_{x+y}]}(\cU),$$
from which we obtain 
$$1=\mbox{dim } T_{[x+y,V]}(\T_C) \geq 2+ \mbox{dim } T_{[C_{x+y},E]}(\cB_{19,10})-\mbox{dim}(\cU),$$
therefore $\mbox{dim } T_{[C_{x+y}, E]}(\cB_{19,10})\leq 53$. Since this bound holds for any $x,y\in C$ and for any rank $2$ vector bundle $E$ on $C_{x+y}$ with $\mbox{det}(E)\cong \omega_{C_{x+y}}$ and $h^0(C_{x+y},E)\geq 10$, it follows that $\cB_{19,10}$ is smooth of dimension $53$ in a neighborhhof of the surface $\sigma^*\bigl(j(C\times C)\bigr)$. The remaining statements are then an immediate consequence of Theorem \ref{thm:trans1}. 
\end{proof}

We can now complete the proof of Theorem \ref{thm:m19}.

\vskip 6pt

\noindent \emph{Proof of Theorem \ref{thm:m19}.} We use Propositions \ref{prop:intnum7} and \ref{prop:intnumb8} coupled with the formulas (\ref{eq:a_and_b}).  We find that $\bigl[\dd2_{19}\bigr]=845\lambda-132\delta_0-\sum_{i=1}^9 b_i\delta_i$, which, as explained in the Introduction, also using \cite{FP},  completes the proof.
\hfill $\Box$

\end{document}